\documentclass[11pt,reqno]{amsart}
\usepackage[T1]{fontenc}
\usepackage[utf8]{inputenc}
\usepackage{lmodern,amsmath,amssymb,amsthm,mathtools,booktabs,array,microtype}
\usepackage[letterpaper,hmargin=1.07in,vmargin=1.04in,headheight=15pt]{geometry}
\usepackage{enumitem,placeins}
\usepackage[unicode,hidelinks]{hyperref}
\hypersetup{pdftitle={Completion of equiangular line systems near the Gerzon bound},
pdfauthor={Valjakas Djaljapayan, Zhen-Qi Liao, Wei-Hsuan Yu}}
\setlist[enumerate]{itemsep=2pt,topsep=4pt}
\allowdisplaybreaks[1]
\numberwithin{equation}{section}
\theoremstyle{plain}
\newtheorem{theorem}{Theorem}[section]
\newtheorem{lemma}[theorem]{Lemma}
\newtheorem{proposition}[theorem]{Proposition}
\newtheorem{corollary}[theorem]{Corollary}
\newtheorem{conjecture}[theorem]{Conjecture}
\theoremstyle{remark}

\newcommand{\R}{\mathbb R}
\newcommand{\Z}{\mathbb Z}
\newcommand{\tr}{\operatorname{tr}}
\newcommand{\rank}{\operatorname{rank}}
\newcommand{\im}{\operatorname{im}}
\newcommand{\Sym}{\operatorname{Sym}}
\newcommand{\spn}{\operatorname{span}}
\newcommand{\B}{\mathcal B}
\newcommand{\norm}[1]{\left\lVert#1\right\rVert}
\newcommand{\ip}[2]{\left\langle#1,#2\right\rangle}
\begin{document}
\title[Completion near the Gerzon bound]{Completion of equiangular line systems\\ near the Gerzon bound}

\author[V. Djaljapayan]{Valjakas Djaljapayan}
\address[All authors]{Department of Mathematics, National Central University, No. 300, Zhongda Road, Zhongli District, Taoyuan City 320317, Taiwan}
\email[Valjakas Djaljapayan]{115281004@cc.ncu.edu.tw}

\author[Z.-Q. Liao]{Zhen-Qi Liao}
\email[Zhen-Qi Liao]{l0911487082@gmail.com}

\author[W.-H. Yu]{Wei-Hsuan Yu}
\email[Wei-Hsuan Yu]{whyu@math.ncu.edu.tw}

\date{15 December 2026}
\subjclass[2020]{Primary 52C35. Secondary 05B40, 15A63, 11H31}
\keywords{Equiangular lines, Gerzon bound, flat bilinear forms, tight spherical designs, rank rigidity}

\begin{abstract}
Let $q\ge3$ be odd, $d_q=q^2-2$ and $D_q=\binom{d_q+1}{2}$.
We prove that every set of $D_q-k$ real equiangular lines of common
cosine $1/q$ in $\R^{d_q}$ has a unique completion to $D_q$ lines
whenever $k\le(q^2+1)/2+\mathbf{1}_{3\nmid q}$.
The proof rests on a sharp rank inequality for flat symmetric
bilinear maps. A refinement gives the range $k\le 0.503q^2$ for
$q\ge101$. For all sufficiently large $q$ the latter conclusion
holds throughout the ambient interval $d_q\le d\le(q+2)^2-3$,
where the lines necessarily span a $d_q$-dimensional subspace.
For unrestricted angles and $d\ge7$, the maximum is either
$\binom{d+1}{2}$ or at most $\lfloor(d^2-5)/2\rfloor$.
Known exclusions of tight spherical designs give upper bounds
of $1101$, $3118$ and $13941$ in dimensions $47$, $79$ and $167$.
We also establish proportional gaps under additional congruence
or covering hypotheses.
\end{abstract}
\maketitle

\section{Introduction}\label{sec:introduction}

Let $N_\alpha(d)$ denote the largest cardinality of a set of lines
through the origin in $\R^d$ whose unit representatives satisfy
$|\langle x_i,x_j\rangle|=\alpha$ for $i\ne j$, where $0\le\alpha<1$.
Write $N(d)=\max_\alpha N_\alpha(d)$. Gerzon's absolute bound
\cite{LemmensSeidel1973} is
\[
 N(d)\le \binom{d+1}{2}.
\]
A system attaining this bound is called \emph{tight}. Its rank-one
projectors form a basis of the real symmetric matrices. If a system
falls short of the bound by $k$, its projectors leave a space of
dimension $k$ unaccounted for. We ask when this space contains
the projectors needed to complete the system.

For an odd integer $q\ge3$ put
\begin{equation}\label{eq:critical-parameters}
 d_q=q^2-2,\qquad D_q=\binom{d_q+1}{2},\qquad R_q=(q+2)^2-3.
\end{equation}
At the \emph{critical dimension} $d_q$ the relative bound for
cosine $1/q$ agrees with the absolute bound. The integer
$k=D_q-n$ will be called the deficiency at this angle.
A completion retains all $n$ original lines and adds $k$ distinct
lines at the same angle. Uniqueness refers to the added set of
lines with the original system fixed in its span.

\subsection{Main results}
The largest deficiency covered by our main theorem is
\[
 L_q=\begin{cases}
 (q^2+1)/2+\mathbf{1}_{3\nmid q},&3\le q<101,\\
 \lfloor0.503q^2\rfloor,&q\ge101 .
 \end{cases}
\]
Here the indicator adds one precisely when $3$ does not divide $q$.

\begin{theorem}[Completion at the critical dimension]\label{thm:completion}
Let $q\ge3$ be odd. Every system of $D_q-k$ lines of common
cosine $1/q$ in $\R^{d_q}$ with $0\le k\le L_q$ has a unique
completion to $D_q$ lines in that space.
\end{theorem}

Two integer rank bounds give $k\le(q^2+1)/2+\mathbf{1}_{3\nmid q}$ as a sufficient condition for every odd $q\ge3$.
The improvement for $q\ge101$ uses additional metric identities
satisfied by the residual space. In both ranges we start with
an arbitrary partial system. No ambient tight system is assumed.
There is also a larger range for uniqueness alone.
By Corollary~\ref{cor:overlap}, for odd $q\ge11$ a completion,
if one exists, is unique whenever $k<(q-1)(q^2-1)$.

\begin{corollary}[An unconditional alternative]\label{cor:global-gap}
For every integer $d\ge7$,
\begin{equation}\label{eq:global-gap}
 N(d)=\binom{d+1}{2}\qquad\text{or}\qquad
 N(d)\le\left\lfloor\frac{d^2-5}{2}\right\rfloor.
\end{equation}
In the second case $N(d_q)\le D_q-L_q-1$ at critical dimensions,
and $N(d)\le\binom d2$ at all other dimensions.
\end{corollary}

In a larger ambient space the obstacle is to recover the dimension
of the span. For example, the orthogonal complement of the original
projectors in $\Sym_{d_q+1}$ has dimension $k+d_q+1$. Even one
extra dimension thus changes the parameter in the completion
argument by an amount comparable to the entire range of the theorem.

\begin{theorem}[Completion in a larger space]\label{thm:ambient}
Suppose that $D_q-k$ equiangular lines of common cosine $1/q$ have
span dimension at most $R_q$. Under either of the following hypotheses
they span $d_q$ dimensions and have a unique completion in their span.
\begin{enumerate}[label=\textup{(\roman*)}]
\item $q\ge5$ is odd and $k=1$.
\item $q$ is sufficiently large and odd, and $0\le k\le L_q$.
\end{enumerate}
\end{theorem}

\begin{corollary}[An interval of dimensions]\label{cor:interval}
Suppose $N(d_q)<D_q$. For odd $q\ge19$,
\[
 N(d)\le D_q-2\qquad(d_q\le d\le R_q).
\]
For all sufficiently large odd $q$ the stronger bound
\begin{equation}\label{eq:plateau}
 N(d)\le D_q-L_q-1\qquad(d_q\le d\le R_q)
\end{equation}
holds under the same exclusion.
\end{corollary}

For small parameters the two arguments give different numerical
improvements. The first numerical column in Table~\ref{tab:intro}
is the bound deduced by Glazyrin and Yu from nonexistence at equality
\cite[after Theorem~4]{GlazyrinYu2018}. The last column uses part
\textup{(i)} of Theorem~\ref{thm:ambient}. The middle column uses
Theorem~\ref{thm:completion} at the left endpoint alone.
\begin{table}[htbp]
\centering
\caption{Unrestricted-angle bounds on three intervals.}\label{tab:intro}
\begin{tabular}{@{}crrr@{}}
\toprule
Interval & Glazyrin--Yu & Here at $d_q$ & Here on the interval\\
\midrule
$47\le d\le75$ & $1\,127$ & $1\,101$ & $1\,126$\\
$79\le d\le116$ & $3\,159$ & $3\,118$ & $3\,158$\\
$167\le d\le221$ & $14\,027$ & $13\,941$ & $14\,026$\\
\bottomrule
\end{tabular}
\end{table}

\subsection{Earlier work and the role of completion}
Lemmens and Seidel \cite{LemmensSeidel1973} recorded the absolute
and relative bounds and Neumann's reciprocal-angle condition.
The tight systems in the dimensions $d_q$ correspond to tight
spherical $5$-designs \cite{DGS1977}. At the prescribed cosine $1/q$,
Yu \cite[Theorem~1.1]{Yu2017} obtained the bound $D_q$ for
$d_q\le d\le3q^2-16$. Glazyrin and Yu
\cite[Theorems~2 and~4]{GlazyrinYu2018} proved the unrestricted
bound $D_q$ on $[d_q,R_q]$ for $q\ge19$ and determined the span
at equality. Excluding equality then gives $D_q-1$.
See also the semidefinite bounds of de Laat et al.\
\cite[Section~6.1]{deLaat2022} and the pillar decomposition of
King and Tang \cite{KingTang2019}.

Balla's matrix projection theorem \cite[Theorem~1.2]{Balla2025}
gives $N_{1/q}(d)\le\max\{D_q,2d\}$. We use it to localize the
angle and use its underlying projection inequality to control
the span. The eventual fixed-angle results of Jiang et al.\
\cite{JiangEtAl2021}, Ge and Liu's work on Balla's stronger conjecture \cite{GeLiu}, and our prescribed-angle results \cite{DLY} concern a different dependence on the angle.
Here $q$ grows and the ambient dimension is of order $q^2$.
For cosine $1/3$ there are also classification results for maximal
Seidel matrices \cite{CKMY2021}. Near equality in the relative
bound, Greaves et al.\ \cite[Theorem~5.21 and Remark~5.22]{GKMS2016}
gave spectral restrictions on Seidel matrices.

The distinction between the earlier bounds and our main result
can be seen at $q=7$. Nonexistence at equality rules out $1128$
lines in dimension $47$. We prove that every system with
$1102$ through $1127$ lines there would complete to $1128$ lines. The same mechanism applies throughout the range of Theorem~\ref{thm:completion}. The arithmetic inputs of
Bannai, Munemasa and Venkov \cite{BMV2005}, Nebe and Venkov
\cite{NebeVenkov2013} and Xu \cite{Xu2026} exclude particular tight
endpoints. We use those exclusions only after proving completion.

\subsection{Method}
For representatives of squared norm $q$, put $P_i=v_iv_i^{\mathsf T}$.
The inner product
\[
 g(A,C)=\tr(AC)-q^{-2}\tr(A)\tr(C)
\]
makes the $P_i$ orthogonal. In dimension $d_q$ its inverse metric
has a completely symmetric fourth-order tensor. After subtracting
the contributions of the $P_i$ we obtain a flat bilinear map with
target dimension $k$. If no line can be added, the coefficient
space of this map contains no rank-one form. For the effective
source dimension $s$, the key inequalities are
\[
 \left\lceil\frac{q^2k}{q^2-1+k}\right\rceil\le s
 \le\left\lfloor\frac{2k}{3}\right\rfloor .
\]
The lower bound uses two traces. The upper bound follows from a
rank estimate for pairs of subspaces, proved in Section~\ref{sec:flat}.
The coefficient $3/2$ in the equivalent inequality $k\ge3s/2$
is sharp for abstract flat maps.

We next refine the trace argument and study the span by projecting
onto leading eigenspaces of the frame operator. Finally, we obtain
gaps of order $q^4$ under extra arithmetic hypotheses. The last
section explains why such gaps are needed for a strict asymptotic
improvement of Gerzon's bound.

Throughout, $\Sym_d$ is the space of real symmetric $d\times d$
matrices. Subscripts $\mathrm F$ and $\mathrm{op}$ denote the
Frobenius and operator norms. We write $A\succeq0$ for positive
semidefiniteness and $J$ for the all-ones matrix of the indicated size.

\section{The rank of a flat bilinear map}\label{sec:flat}
Let $W,E$ be finite-dimensional real Euclidean spaces. A symmetric
bilinear map $\beta:W\times W\to E$ is \emph{flat} if
\begin{equation}\label{eq:flat}
 \langle\beta(x,y),\beta(z,w)\rangle
 =\langle\beta(x,z),\beta(y,w)\rangle .
\end{equation}
Together with symmetry this makes the four-linear expression fully
symmetric. We assume that the values of $\beta$ span $E$. Put
\[
 J_x y=\beta(x,y),\qquad
 \mathcal F(V)=\spn\{\beta(v,w):v\in V,\ w\in W\},\qquad
 B_h(z,w)=\langle h,\beta(z,w)\rangle .
\]
For subspaces $V,U\subseteq W$, let $p(V,U)$ be the rank of the
pairing between $\mathcal F(V)$ and $\mathcal F(U)$ induced by the
inner product of $E$. We call the pair nondegenerate if
$\beta(v,U)=0$ for $v\in V$ forces $v=0$, and likewise after
interchanging the two subspaces.

\begin{lemma}[Pairing rank]\label{lem:pair}
If no coefficient form $B_h$ has rank one, then every nondegenerate
pair satisfies
\begin{equation}\label{eq:pair}
 p(V,U)\ge \tfrac34(\dim V+\dim U).
\end{equation}
In addition, if both subspaces are nonzero and
$\beta(v,u)\ne0$ for all nonzero $v\in V,u\in U$, then
$\dim\spn\beta(V,U)\ge\dim V+\dim U-1$. This last assertion
requires no restriction on coefficient ranks.
\end{lemma}

\begin{proof}
Write $a=\dim V$, $c=\dim U$. We first prove the last assertion.
Minimize $\|\beta(x,y)\|^2$ on the product of the unit spheres of
$V$ and $U$. At a minimizing pair, $e=\beta(x,y)\ne0$ and the map
\[
 (v,u)\longmapsto\beta(v,y)+\beta(x,u),
 \qquad v\in V\cap x^\perp,\quad u\in U\cap y^\perp
\]
has image perpendicular to $e$. If a nonzero pair lies in its
kernel, normalize $x+tv$ and $y+tu$ separately. The coefficient
of $t^2$ in the objective is
\[
 2\langle e,\beta(v,u)\rangle-(\|v\|^2+\|u\|^2)\|e\|^2
 =-2\|\beta(v,y)\|^2-(\|v\|^2+\|u\|^2)\|e\|^2<0
\]
by flatness. This contradicts minimality. The image and $e$ thus
give at least $a+c-1$ dimensions.

We prove \eqref{eq:pair} by induction on $a+c$. If one space is
zero, both are zero. Suppose there are nonzero $x\in V$, $y\in U$
with $\beta(x,y)=0$. Set
\[
 Y=U\cap\ker J_x,\qquad V_0=\{v\in V:\beta(v,Y)=0\}.
\]
Both are nonzero proper subspaces, since $x\in V_0$ and the pair
is nondegenerate. Choose complements $V=V_0\oplus V_1$ and
$U=Y\oplus U_1$. The pairs $(V_0,U_1)$ and $(V_1,Y)$ are
nondegenerate. For example, the right kernel of the first lies
in $U_1\cap\ker J_x=0$, and its left kernel annihilates all of $U$.
Flatness gives $\mathcal F(V_0)\perp\mathcal F(Y)$. Restrict the
image of $\mathcal F(U)\to\mathcal F(V)^*$ to $\mathcal F(V_0)$.
The kernel of restriction contains the image of $\mathcal F(Y)$.
It follows that
\[
 p(V,U)\ge p(V_0,U)+p(V,Y)
 \ge p(V_0,U_1)+p(V_1,Y),
\]
and induction applies.

In the remaining case $H=\spn\beta(V,U)$ lies in both
$\mathcal F(V)$ and $\mathcal F(U)$. Positivity and the first
part of the proof give $p(V,U)\ge\dim H\ge a+c-1$. This suffices
for $a+c\ge4$. If $V=\R x$ and $U=\R y$, the form
$B_{\beta(x,y)}=J_x^{\mathsf T}J_y$ has rank $p(V,U)$. It is nonzero
and hence has rank at least two.

By symmetry the last case is $V=\R x$, $\dim U=2$.
If $p(V,U)=2$, the orthogonal projection of $\mathcal F(U)$ onto
$\mathcal F(V)$ has image $H=J_xU$. Denote the projection onto $H$
by $P_H$. For $h=J_xy$ with $y\in U$, flatness gives
\[
 B_h(z,w)=\langle J_xz,J_yw\rangle
         =\langle P_HJ_xz,J_yw\rangle.
\]
Every such form kills $\ker(P_HJ_x)$, to which $U$ is a complement.
For $h_0=P_H\beta(x,x)$ its restriction to $U$ is
$\langle J_x\cdot,J_x\cdot\rangle$, which is positive definite.
Choose $h\in H$ independent of $h_0$. The two restrictions remain
independent because they determine the full forms and $h\mapsto B_h$
is injective. Diagonalize the second form relative to the first.
The two eigenvalues are distinct. Subtracting either eigenvalue times
the first form gives a form of rank one on $U$, and hence on $W$,
a contradiction.
\end{proof}

\begin{corollary}\label{cor:flat}
If the common kernel $\{x:\beta(x,W)=0\}$ is zero and no coefficient
form has rank one, then $\dim E\ge3\dim W/2$.
\end{corollary}
\begin{proof}
Apply Lemma~\ref{lem:pair} with $V=U=W$.
\end{proof}

\begin{corollary}[Successive extraction]\label{cor:remove}
Let the common kernel be zero and put $s=\dim W$, $k=\dim E$.
Some orthonormal basis of $E$ gives at least $3s-2k$ rank-one
coefficient forms. In particular, if $k=s+e$ with $e\ge0$,
at most $3e$ forms need remain after extraction.
\end{corollary}
\begin{proof}
Choose an orthonormal family of maximal size $j$ giving rank-one
forms. Project $\beta$ to the orthogonal complement of the family.
The projected map is flat since each removed term in the four-linear
identity is fully symmetric. Its values span a space of dimension
$k-j$. Its common kernel has dimension at most $j$, since the $j$
removed rank-one forms have kernels of codimension one and the
intersection of all the kernels is zero. Restrict to the orthogonal
complement of this common kernel. No rank-one coefficient form
remains by maximality, so Corollary~\ref{cor:flat} gives
$k-j\ge3(s-j)/2$.
\end{proof}

Morvan \cite[Theorem~5]{Morvan} proves complete decomposition
for $k=s+1$ and $s\ge4$. One can recover this case from the
argument above. The remaining target dimension is at most three,
so the remaining effective source has dimension at most two.
A nonzero remainder on a line has rank one. On a plane the rank
bound forces three independent forms, which span the entire space
of symmetric forms and hence contain a rank-one form. Both cases
contradict maximality. For $k\ge s+2$ the same argument gives
a quantitative extraction bound without requiring complete
decomposition. In particular a first rank-one form is forced
whenever $k<3s/2$.

\subsection{Sharpness for abstract flat maps}
The equal-dimensional case is part of the classical theory of flat
forms \cite[Proposition~6]{DajczerTojeiro1992}.
The positive semidefinite fourth-order tensor of a flat map is also
the middle catalecticant of a quartic. For the moment problem in
this setting see Blekherman \cite{Blekherman}. Related low-rank
results on completely symmetric states appear in
\cite[Lemma~23 and Theorem~24]{ChenEtAl}. The four-dimensional
rank-six example of Zafindratafa, recalled by Morvan
\cite[Section~5.2.1]{Morvan}, already implies sharpness by direct
sums. We give a self-contained realization to specify precisely
which hypotheses admit equality.

For $\epsilon\in\{\pm1\}^3$ let $v_\epsilon=(1,\epsilon_1,\epsilon_2,
\epsilon_3)^{\mathsf T}$, $P_\epsilon=v_\epsilon v_\epsilon^{\mathsf T}$,
and $\chi_\epsilon=\epsilon_1\epsilon_2\epsilon_3$. The only relation
up to scale is $\sum_\epsilon\chi_\epsilon P_\epsilon=0$, since the
entries give the seven distinct characters of degree at most two.
Write $+$ for the all-positive triple and consider
\[
 T=\sum_{\epsilon\ne+}P_\epsilon\otimes P_\epsilon
                  -\tfrac17 P_+\otimes P_+ .
\]
Here $P\otimes P$ denotes the operator $A\mapsto\tr(PA)P$.
With $A$ the matrix of the other seven vectorized $P_\epsilon$ and
$u=(\chi_\epsilon)_{\epsilon\ne+}$, this reads
$T=A(I-uu^{\mathsf T}/7)A^{\mathsf T}$. It is positive semidefinite,
fully symmetric and of rank six. Its image $A(u^\perp)$ contains
none of the eight projectors up to scale. Every matrix in the image
has constant diagonal, so any nonzero symmetric rank-one matrix
in it would have to be a multiple of one of these eight matrices.
Factor $T=\sum_{j=1}^6B_j\otimes B_j$. Contraction gives
$\sum_jB_j^2=4(8I-8P_+/7)\succ0$, proving triviality of the
common kernel. The $B_j$ define the required flat map. Orthogonal
direct sums preserve these properties. The extra metric identities
used below need not hold for this example.

\section{Completion from the residual tensor}\label{sec:residual}
Fix an odd $q\ge3$ and set $d=d_q$. Let $n=D_q-k$
and choose representatives $v_i\in\R^d$ of squared norm $q$, so
$v_i^{\mathsf T}v_j=\pm1$ for $i\ne j$. Write
$P_i=v_iv_i^{\mathsf T}$. Since $d<q^2$, the form
$g(A,C)=\tr(AC)-\tr(A)\tr(C)/q^2$ is positive definite on $\Sym_d$.
We have $g(P_i,P_j)=(q^2-1)\delta_{ij}$. Put
\[
 \B=\spn\{P_i:1\le i\le n\}^{\perp_g},\qquad
 \dim\B=k .
\]
A line can be added exactly when $\B$ contains a rank-one matrix.
Indeed, after rescaling such a matrix to $yy^{\mathsf T}$ with
$\|y\|^2=q$, we obtain $(v_i^{\mathsf T}y)^2=1$ for all $i$.
Conversely these equations give $yy^{\mathsf T}\in\B$.
Projectively this asks whether $\mathbb P(\B)$ meets the real
quadratic Veronese variety.

\begin{lemma}[Residual tensor]\label{lem:tensor}
Choose a $g$-orthonormal basis $B_1,\ldots,B_k$ of $\B$.
For $A\in\Sym_d$ put $\Phi(A)=\sum_j\tr(B_j A)B_j$ and $R=\Phi(I_d)$.
Then $\sum_j B_j\otimes B_j$ is fully symmetric and
\begin{align}
 \Phi(A)&=A+\tfrac12\tr(A)I_d-\tfrac1{q^2-1}\sum_i\tr(P_iA)P_i
          =\sum_jB_j A B_j, \label{eq:tensor}\\
 R&=\tfrac{q^2}2 I_d-\tfrac q{q^2-1}\sum_iP_i=\sum_jB_j^2,\notag\\
 \tr R&=q^2c,\quad \tr(R^2)=q^2c(1+c),\qquad c=k/(q^2-1). \label{eq:traces}
\end{align}
For symmetric $A,C$ one has
\[
 \tr\Phi(A)=\tr(AR),\qquad
 g(\Phi(A),\Phi(C))=\tr(A\Phi(C)).
\]
\end{lemma}
\begin{proof}
The operator representing $g$ in the Frobenius metric has inverse
$A\mapsto A+\tr(A)I_d/(q^2-d)$. Its tensor is the sum of the squares
of the members of a $g$-orthonormal basis. Use the $B_j$ together
with the $P_i/\sqrt{q^2-1}$. As $q^2-d=2$, the inverse has tensor
\[
 \tfrac12(\delta_{ij}\delta_{hl}+\delta_{ih}\delta_{jl}
                       +\delta_{il}\delta_{jh}).
\]
Subtracting $(q^2-1)^{-1}\sum_i v_i^{\otimes4}$ preserves full symmetry,
so exchanging the middle indices proves the second expression in
\eqref{eq:tensor}. The two pairing formulas follow by expansion.
Writing $t_j=\tr B_j$ gives $R=\sum_jt_jB_j=\sum_jB_j^2$.
Thus $\tr R=\sum_jt_j^2=k+\tr R/q^2$, and
$g(R,R)=\sum_jt_j^2=\tr R$. This proves \eqref{eq:traces}.
\end{proof}

\begin{proposition}[Integer obstruction]\label{prop:integer}
If $k>0$ and the system admits no additional line of the given
angle in $\R^d$, then
\begin{equation}\label{eq:integral}
 \left\lceil\frac{q^2k}{q^2-1+k}\right\rceil
 \le \rank R\le\left\lfloor\frac{2k}{3}\right\rfloor .
\end{equation}
In particular $k\ge(q^2+3)/2+\mathbf{1}_{3\nmid q}$.
\end{proposition}
\begin{proof}
Put $W=\im R$ and $s=\dim W$. The lower bound follows from
$(\tr R)^2\le s\tr(R^2)$. Since $R=\sum_j B_j^2$, each $B_j$
vanishes on $W^\perp$ and preserves $W$. The map
\[
 \beta:W\times W\to\R^k,\qquad
 \beta(x,y)=(x^{\mathsf T}B_jy)_{j=1}^k
\]
is flat by Lemma~\ref{lem:tensor}. Its values span $\R^k$ by
independence of the $B_j$, and its common kernel is zero.
A rank-one coefficient form on $W$ would have rank one on $\R^d$
and would supply another line. Corollary~\ref{cor:flat} now gives $k\ge3s/2$.

Ignoring rounding gives $k\ge q^2/2+1$, so $k\ge k_*=(q^2+3)/2$
by integrality. If $3\nmid q$ then $k_*\equiv2\pmod3$, so
$2k_*/3$ has fractional part $1/3$. Yet
\[
 \frac{2k_*}{3}-\frac{q^2k_*}{q^2-1+k_*}
 =\frac{k_*}{3(q^2-1+k_*)}<\frac13 .
\]
Thus no integer satisfies \eqref{eq:integral} at $k=k_*$ in
this case, giving the extra unit in the lower bound.
\end{proof}

\begin{lemma}[Uniqueness for small deficiencies]\label{lem:smallunique}
A completion in $\R^{d_q}$ is unique whenever $k\le q^2-2$.
\end{lemma}
\begin{proof}
Suppose one completion exists. The matrices of its $k$ added lines
form a basis of $\B$. If a nonzero linear combination uses exactly
$l$ members, it is $YCY^{\mathsf T}$ for the corresponding $l$
columns of squared norm $q$ and a nonsingular diagonal $C$. The
rank inequality for a product and the two Gram traces give
\[
 \rank(YCY^{\mathsf T})\ge2\rank Y-l
 \ge\frac{2q^2l}{q^2+l-1}-l.
\]
For $2\le l\le q^2-2$ the last expression exceeds one by
$(l-1)(q^2-l-1)/(q^2+l-1)$. Hence the only rank-one directions
in $\B$ give exactly the added lines.
\end{proof}

\begin{proof}[Proof of Theorem~\ref{thm:completion} in the first range]
Assume $0\le k\le(q^2+1)/2+\mathbf{1}_{3\nmid q}$.
Extend until no further line can be added. The deficiency decreases
at each step and remains nonnegative. Proposition~\ref{prop:integer}
rules out a positive final deficiency. Apply Lemma~\ref{lem:smallunique},
since $(q^2+3)/2\le q^2-2$ for $q\ge3$.
\end{proof}

\section{A larger completion range}\label{sec:refine}

\begin{theorem}\label{thm:refine}
Let $q\ge101$ be odd and $d=d_q$.
Every system of $D_q-k$ equiangular lines of common cosine $1/q$
in $\R^d$ with $0\le k\le 0.503q^2$ has a unique completion
in $\R^d$.
\end{theorem}

Suppose that $k>0$ and no further line can be added. We use the
notation of Lemma~\ref{lem:tensor}, with $R=\Phi(I_d)$,
$W=\im R$, $s=\dim W$ and $c=k/(q^2-1)$. The flat map
$\beta(x,y)=(x^{\mathsf T}B_i y)_{i=1}^k$ on $W$ has trivial
common kernel and no rank-one coefficient form. Lemma~\ref{lem:pair}
gives $r=k-3s/2\ge0$. When $k$ is close to $q^2/2$, the trace
identities force $R$ to be close to $3I_W/2$ in Frobenius norm.
We will find two subspaces on which the mean eigenvalues of the
compressions of $R$ are too small for this to hold.

\subsection{A chain of subspaces}

For $V\subseteq W$ write
\[
 V^\circ=\{y\in W:\beta(V,y)=0\},\qquad
 T_V=(V^\circ)^\perp,\qquad t(V)=\dim T_V.
\]
Here and below $\perp$ denotes Euclidean orthogonality.
By flatness $\mathcal F(V)\perp\mathcal F(V^\circ)$, so every
coefficient form $B_e$ with $e\in\mathcal F(V)$ is supported on
$T_V$. We also have
\begin{equation}\label{eq:ref-regular}
 \dim\mathcal F(V)\ge t(V).
\end{equation}
The claim is immediate for $V=0$. Otherwise take $x\in V$ for
which $J_x=\beta(x,\cdot)$ has maximum rank. For each $y\in V$,
$J_y(\ker J_x)\subseteq\im J_x$. To see this, choose bases in
which $J_x$ has just one nonzero block, an invertible leading
block. In the minors of $J_x+zJ_y$ bordering this block, the
linear coefficient of $z$ vanishes, so the opposite block of $J_y$
is zero. Flatness also gives $J_y(\ker J_x)\perp\im J_x$.
Thus $\ker J_x=V^\circ$, proving~\eqref{eq:ref-regular}.

\begin{lemma}\label{lem:ref-chain}
For every integer $v\ge1$ with $4v+4r\le s$, there are
$v$-dimensional subspaces $V,U$ of $W$ with
\[
 \beta(V,U)=0,\qquad t(V),t(U)\le 3v+4r .
\]
\end{lemma}
\begin{proof}
Call $A$ closed if $A^{\circ\circ}=A$. The operation $\circ$
reverses inclusions and satisfies $A^{\circ\circ\circ}=A^\circ$
since $A\subseteq A^{\circ\circ}$. Take a maximal chain of
closed subspaces from $0$ to $W$. For consecutive terms
$A\subsetneq A'$ put
\[
 u=\dim A,\quad t=t(A),\quad
 a'=\dim A'-u,\quad b'=t(A')-t.
\]
Choose complements $A'=A\oplus L$ and
$A^\circ=(A')^\circ\oplus H$. Both $L$ and $H$ are nonzero.
If $\beta(x,y)=0$ for nonzero $x\in L$, $y\in H$, then
$(A+\R x)^{\circ\circ}$ lies strictly between $A$ and $A'$.
Indeed it contains $x$ and its annihilator contains
$y\notin (A')^\circ$. This contradicts maximality.

The spaces $\mathcal F(A)$, $\spn\beta(L,H)$ and
$\mathcal F((A')^\circ)$ are pairwise orthogonal. The middle
space lies in both $\mathcal F(A')$ and $\mathcal F(A^\circ)$.
For the last space apply Lemma~\ref{lem:pair} to $(A')^\circ$
and a complement of $A'$ in $W$. The pair is nondegenerate by
closedness of $A'$. Using~\eqref{eq:ref-regular} for the first
space and the dimension bound in Lemma~\ref{lem:pair} for the
middle one gives
\[
 k\ge t+(a'+b'-1)+\tfrac34(2s-u-a'-t-b').
\]
Consequently $t(A')\le3u+4r+4-a'$. Choose the consecutive terms
with $u<v\le u+a'$. Then $t(A')\le3v+4r$, and we can choose a
$v$-dimensional $V$ between $A$ and $A'$. Applying $\circ$ and
reversing the chain gives another maximal chain. It contains
$(A')^\circ$ of dimension at least $s-3v-4r\ge v$, so the same
construction gives $U\subseteq(A')^\circ$ as required.
\end{proof}

\subsection{Trace estimates on the two subspaces}

\begin{proof}[Proof of Theorem~\ref{thm:refine}]
Continue under the assumption that $k>0$ and the system admits
no further line. All operators below act on $W$, with identity
$I$ and orthogonal projections $P_A$ onto subspaces $A$. Set
\[
 u=r/q^2,\qquad Z=R-\tfrac32 I,\qquad e=\norm{Z}_F^2/q^2 .
\]
By Lemma~\ref{lem:tensor}, $q^2c/(1+c)\le s\le2k/3$, so
$k\ge q^2/2+1$. As $q^2\ge10^4$, the two trace identities give
\begin{equation}\label{eq:ref-upper}
 \tfrac13\le s/q^2\le0.336,\qquad
 e=c\bigl(c-\tfrac12-\tfrac{3}{2q^2}\bigr)-\tfrac32 u
 \le0.00151-1.5u .
\end{equation}
For the last inequality substitute $c\le0.503q^2/(q^2-1)$ into
the increasing quadratic. Put
\[
 v=\lceil q^2/125\rceil,\qquad x=v/q^2,\qquad d_*=3x+4u .
\]
Then $0.008\le x\le0.0081$, $0\le u\le0.00101$ and
$d_*\le0.0284$. In particular $4v+4r<s$, so we can take $V,U$
from Lemma~\ref{lem:ref-chain}.

\smallskip
\noindent\textit{A single compression.}
Write $w_V=\tr(P_V R)$ and similarly for $U$. We claim that
\begin{equation}\label{eq:ref-compression}
 \frac{w_V}{v}\le 1+\sqrt{\frac{d_*(d_*-x)}{0.664x}}
 \le 1.271+57u ,
\end{equation}
and the same holds for $U$. Set $T=T_V$, $t=\dim T$,
$N=\Phi(P_T)$ and $X=\tr N=\tr(P_T R)$. By
\eqref{eq:ref-regular}, an orthogonal change of the coefficient
basis makes at least $t$ of the $B_i$ supported on $T$.
Each has squared Frobenius norm at least one. Hence
\[
 A=\tr(P_T N)-t=\sum_i\norm{P_TB_iP_T}_F^2-t\ge0 .
\]
Also $X-t\le t/2+q\sqrt{te}$ by Cauchy--Schwarz. Thus
\[
 0\le h=\frac{X-t}{s-t}
 \le\frac{0.0284/2+\sqrt{0.0284\cdot0.00151}}{1/3-0.0284}
 <0.07 .
\]
Put $D=N-P_T-h(I-P_T)$ and $L=t/\sqrt{q^2-s+t}$.
Lemma~\ref{lem:tensor} yields $\norm N_F^2=\tr(P_TN)+X^2/q^2$,
whence
\begin{align*}
 \tr(P_TD)&=A,\\
 \norm D_F^2&=X^2/q^2-(X-t)^2/(s-t)-(1-2h)A
 \le L^2-(1-2h)A .
\end{align*}
The last bound maximizes the quadratic in $X$. For $z\in V$,
each $B_i z$ lies in $T$, giving $Nz=Rz$. We do not need
$V\subseteq T$. In particular $w_V-v\le\sqrt v L$, which
proves the first bound in~\eqref{eq:ref-compression} if $t<2v$
since $4x^2\le d_*(d_*-x)$.

For $t\ge2v$ let $a_0=v/t$, $B=v-v^2/t$ and
$z=v-\tr(P_VP_T)\ge0$. Pairing $D$ with $P_V-a_0P_T$ gives
\begin{align*}
 w_V-v
 &\le -(1-h)z+a_0 A
 +\sqrt{B+2a_0z}\sqrt{L^2-(1-2h)A}\\
 &\le \sqrt B L+
 \left(\frac{a_0 L}{\sqrt B}-1+h\right)z
 +\left(a_0-\frac{(1-2h)\sqrt B}{2L}\right)A
 \le \sqrt B L .
\end{align*}
The second step uses the arithmetic--geometric mean inequality.
Both coefficients in parentheses are negative since $a_0\le1/2$,
$B\ge0.004q^2$ and $L\le0.035q$. As
$\sqrt B L=\sqrt{vt(t-v)/(q^2-s+t)}$, this proves the first
bound in~\eqref{eq:ref-compression}. The second follows from
\[
 \sqrt{(3x+4u)(2x+4u)}\le\sqrt6\,x+10u/\sqrt6
\]
and the stated bounds on $x$.

\smallskip
\noindent\textit{Combining the compressions.}
Set $M_V=\Phi(P_V)$, $M_U=\Phi(P_U)$ and
\[
 Y=P_V+P_U-M_V-M_U,\qquad w=\frac{w_V+w_U}{2v},\qquad
 \theta=\frac{\tr(P_VP_U)}{q^2},\qquad \gamma=\frac{x}{d_*}-3x .
\]
Since $\Phi$ is self-adjoint in the Frobenius inner product and
$\Phi(R)=(1+c)R$ by $g$-orthonormality, we have
$\ip{M_V}{Z}_F=(c-1/2)w_V\ge0$. Thus
\[
 -\ip{Y}{Z}_F/q^2\ge2x(1.5-w).
\]
The operator $M_V=\sum_i B_iP_VB_i$ is supported on $T_V$, so
$\norm{M_V}_F^2\ge w_V^2/(q^2d_*)$. Lemma~\ref{lem:tensor} gives
\[
 \norm{P_V-M_V}_F^2=v-\norm{M_V}_F^2+2w_V^2/q^2 .
\]
The corresponding formulas hold for $U$. Since $\beta(V,U)=0$,
$M_VP_U=M_UP_V=0$. Expanding
$g(M_V,M_U)=\tr(P_VM_U)=0$ gives
$\ip{M_V}{M_U}_F=w_Vw_U/q^2$. Consequently
\[
 \norm Y_F^2\le2v+2q^2\theta-
 (1/d_*-3)(w_V^2+w_U^2)/q^2
 \le2q^2x(1-\gamma w^2)+2q^2\theta .
\]
We also have $P_VRP_U=0$ because $R=\sum_i(\tr B_i)B_i$.
For $\alpha=2/5$ it follows that
\[
 \norm{Z+\alpha Y}_F^2/q^2
 \ge \norm{P_V(Z+\alpha Y)P_U}_F^2/q^2
 =(1.5-2\alpha)^2\theta .
\]
Expanding the left side and using $(1.5-2\alpha)^2>2\alpha^2$
eliminates the overlap term and yields
\[
 e\ge 2x\alpha\bigl(3-2w-\alpha+\alpha\gamma w^2\bigr).
\]
Now $1/3\ge\gamma\ge1/3-4u/(9x)-3x\ge0.309-56u>0$.
The expression in parentheses decreases on
$0\le w\le1.271+57u$. Substitution of this upper endpoint gives
\[
 e\ge0.0064\bigl(0.058-114u+0.4(0.309-56u)(1.271)^2\bigr)
 >0.00164-0.97u .
\]
Here the parenthesis is positive throughout $0\le u\le0.00101$.
This contradicts~\eqref{eq:ref-upper}. We can therefore add a
line whenever $k>0$ and repeat until $k=0$. The preceding
uniqueness argument applies since $k\le q^2-2$.
\end{proof}

\section{Uniqueness at larger deficiencies}\label{sec:unique}

\begin{theorem}\label{thm:unique}
Let $q\ge11$ be odd, $b=q^2-1$, $d=q^2-2$ and
$k_0=(q-1)b$. Let $u_1,\ldots,u_\ell$ be unit representatives
of equiangular lines in $\R^d$ with common cosine $1/q$.
Suppose $y$ is a unit vector on none of these lines and
$yy^{\mathsf T}$ belongs to the span of the projectors
$Y_i=u_iu_i^{\mathsf T}$. Then
\[
 k=\#\{i:|\ip{u_i}{y}|\ne 1/q\}\ge k_0.
\]
At equality exactly $p_0=q(q-1)$ of these $k_0$ exceptional
lines have absolute inner product $\sqrt{q+1}/q$ with $y$.
Oriented towards $y$, their representatives have pairwise inner
product $1/q$ and their sum is a positive multiple of $y$.
The other $k_0-p_0$ exceptional lines are orthogonal to $y$.
\end{theorem}

\begin{proof}
Write $a_i=\ip{u_i}{y}$ and $c_i=(q^2a_i^2-1)/b$. The projectors
are $g$-orthogonal of squared $g$-norm $b/q^2$, so expansion,
trace and squared norm give
\begin{equation}\label{eq:ref-expansion}
 yy^{\mathsf T}=\sum_i c_iY_i,\qquad
 \sum_i c_i=1,\qquad \sum_i c_i^2=1 .
\end{equation}
Assume $k\le k_0$ and discard the zero coefficients. We first
show $|a_i|<2/3$ on this support.

Use Lemma~\ref{lem:tensor} for the remaining $k$ projectors,
with the representatives scaled by $\sqrt q$. Let $B_j$ be the
residual basis, $\tau=(\tr B_j)_j$ and
$\beta(v,w)=(v^{\mathsf T}B_jw)_j$ on $\R^d$.
By $g$-orthogonality $\beta(y,y)=\beta(u_i,u_i)=\tau/q^2$.
Fix $i$, orient $u_i$ so that $a_i\ge0$, and write $v=y-u_i$,
$w=1-a_i>0$. Flatness gives
$\norm{\beta(y,u_i)}^2=\norm{\tau/q^2}^2$, so expansion of
$\beta(v,v)=2(\tau/q^2-\beta(y,u_i))$ yields
\[
 \norm{\beta(v,v)}^2=4\ip{\tau}{\beta(v,v)}/q^2 .
\]
As $\norm v^2=2w$, the residual tensor identity now reads
\begin{align*}
 0\le \frac b{q^2}\norm{\beta(v,v)}^2
 &=\frac{6bw^2}{q^2}-\sum_j\ip{u_j}{v}^4\\
 &=\frac4{q^2}\left(bw-\sum_j\ip{u_j}{v}^2\right).
\end{align*}
By Cauchy--Schwarz the sum of squares is at most
$w\sqrt{6bk/q^2}$. Thus $w\ge\tfrac23(1-\sqrt{6k/(bq^2)})>1/6$.
Rearranging the same identity and using $t-q^2t^2/4\le1/q^2$ gives
\[
 w-\tfrac32w^2
 =b^{-1}\sum_j\bigl(\ip{u_j}{v}^2-\tfrac{q^2}4\ip{u_j}{v}^4\bigr)
 \le k/(bq^2)\le10/121<1/8 .
\]
The left side is at least $1/8$ on $[1/6,1/3]$, proving
$w>1/3$. Hence $c_*=\max_i c_i<4/9$.

Let $P,N$ be the positive and negative supports of $(c_i)$ and
put $p=|P|$,
\[
 M=\sum_{i\in P}c_i,\qquad T=\sum_{i\in P}c_i^2,\qquad
 U=\frac{q^2}b\sum_{i\in N}a_i^2 .
\]
Since $|c_i|=(1-q^2a_i^2)/b\le1/b$ on $N$,
\begin{equation}\label{eq:ref-mass}
 M=1+(k-p)/b-U,\qquad
 T\le1-(M-1-U)/b .
\end{equation}
Indeed $b\sum_{i\in N}c_i^2=\sum_{i\in N}|c_i|(1-q^2a_i^2)
\ge M-1-U$.

Set $a=1-1/q$ and $f(t)=t/(1-at)$. We claim
\begin{equation}\label{eq:ref-perron}
 q\le\sum_{i\in P}f(c_i).
\end{equation}
By~\eqref{eq:ref-expansion},
$\sum_{i\in P}c_iY_i\succeq yy^{\mathsf T}$. The Gram matrix
of the columns $\sqrt{c_i}u_i$ for $i\in P$ therefore has largest
eigenvalue at least one. For a corresponding eigenvector $z$,
taking absolute values off the diagonal and applying
Cauchy--Schwarz gives
\[
 \sum_{i\in P}(1-ac_i)z_i^2
 \le q^{-1}\left(\sum_{i\in P}\sqrt{c_i}|z_i|\right)^2
 \le q^{-1}\sum_{i\in P}f(c_i)\sum_{i\in P}(1-ac_i)z_i^2 .
\]
The sum on the left is positive, proving~\eqref{eq:ref-perron}.

Set $c_0=q/b$, $M_0=p_0c_0$, $T_0=p_0c_0^2$ and
$\delta=M_0-M$. Direct substitution gives
\[
 p_0 f(c_0)=q,\qquad M_0=1+(k_0-p_0)/b,\qquad
 T_0=1-(M_0-1)/b .
\]
Thus~\eqref{eq:ref-mass} gives $p-p_0\le b(\delta-U)$ and
$T-T_0\le(\delta+U)/b$. For $A=(q+1)/(q-1)$ it follows that
\[
 0\le S=\sum_{i\in P}(c_i-c_0)^2
 =T-T_0+2c_0\delta+c_0^2(p-p_0)\le A\delta-U .
\]
In particular $\delta\ge0$. Sum the identity
\[
 (1-ac_0)^2(f(t)-f(c_0))
 =(t-c_0)+a(t-c_0)^2+\frac{a^2t}{1-at}(t-c_0)^2
\]
over $t=c_i$ for $i\in P$. The terms involving $p-p_0$
cancel on comparing with $p_0f(c_0)$. Using~\eqref{eq:ref-perron}
and $a(1+A)=2$, we obtain
\begin{align*}
 0&\le(1-ac_0)^2\left(\sum_{i\in P} f(c_i)-q\right)\\
 &\le-\delta+a(T-T_0+2c_0\delta)+\frac{a^2 c_*}{1-ac_*} S\\
 &\le\left(-1+\frac{2}{q+1}+\frac{2}{b}
               +\frac{A a^2c_*}{1-ac_*}\right)\delta
 \le-\delta/60 .
\end{align*}
The last step uses $Aa^2=1-1/q^2$, $c_*<4/9$ and $q\ge11$.
Hence $\delta=S=U=0$. We have $c_i=c_0$ on $P$, $p=p_0$,
$a_i=0$ on $N$, and $k=k_0$ by~\eqref{eq:ref-mass}.

Orient the vectors in $P$ so that $a_i=\sqrt{q+1}/q$.
Applying~\eqref{eq:ref-expansion} to $y$ yields
\[
 y=\frac{\sqrt{q+1}}b\sum_{i\in P}u_i,\qquad
 \sum_{j\in P}\ip{u_i}{u_j}=b/q=1+(p_0-1)/q\quad(i\in P).
\]
Every off-diagonal inner product in these rows is therefore
positive.
\end{proof}

\begin{corollary}\label{cor:overlap}
For odd $q\ge11$, two systems of $D_q$ lines of common cosine
$1/q$ in the same $\R^{q^2-2}$ coincide if they share more
than $D_q-k_0$ lines, where $k_0=(q-1)(q^2-1)$.
Thus a completion, when it exists, is unique for $k<k_0$.
If distinct systems share exactly $D_q-k_0$ lines, then $q+1$
is a square and their two sets of unshared lines form the points
and blocks of a symmetric $2$-$(k_0,q(q-1),q-1)$ design.
\end{corollary}
\begin{proof}
The projectors of the first system form a basis. Apply
Theorem~\ref{thm:unique} to a unit representative $y$ of a line
in the second system outside the first. All shared lines have
absolute inner product $1/q$ with $y$, proving the bound.
At equality take a shared line with unit representative $u_j$.
Then $(q-1)\sqrt{q+1}=b/\sqrt{q+1}
=|\sum_{i\in P}q\ip{u_i}{u_j}|$ is integral, so $q+1$ is a square.

Let $B$ be the incidence matrix between the unshared lines,
where incidence means absolute inner product $\sqrt{q+1}/q$.
Every row and column has sum $p_0=q(q-1)$. Both sets of unshared
projectors are $g$-orthogonal bases of the same complement with
the same norms. Their change of basis matrix is
$((q+1)B-J)/b$ by~\eqref{eq:ref-expansion}, with $J$ the all-ones
matrix. Orthogonality gives $(BB^{\mathsf T})_{ij}
=(2(q+1)p_0-k_0)/(q+1)^2=q-1$ for $i\ne j$, as required.
\end{proof}

\subsection{The projective intersection}

The equation for one new line has a useful feature over the complex
numbers. We use the complex bilinear extension of the real inner
product in the equations below.

\begin{proposition}\label{prop:real}
Suppose the $v_i$ span $\R^d$. The projective scheme in
$\mathbb P^{d-1}_{\mathbb C}$ defined by
\[
 q(v_i^{\mathsf T}y)^2=y^{\mathsf T}y\qquad(1\le i\le n)
\]
is finite and reduced, and all its points are real. At $d=d_q$
its quadratic Veronese image is the intersection of the Veronese
variety with $\mathbb P(\B_{\mathbb C})$.
For $0\le k\le L_q$ in this dimension the scheme has exactly $k$
points, and the corresponding matrices form a basis of $\B$.
\end{proposition}
\begin{proof}
Reorder the representatives so that the first $d$ form a basis.
If $v_1^{\mathsf T}y=0$, the equations imply $v_i^{\mathsf T}y=0$
for every $i$. This is impossible at a projective point.
In the affine chart $v_1^{\mathsf T}y=1$ use coordinates
$t_i=v_i^{\mathsf T}y$ for $2\le i\le d$. Subtracting the first
equation from the others gives $t_i^2=1$. Hence the coordinate
ring is a quotient of a finite product of copies of $\mathbb C$
indexed by real sign vectors. The quotient keeps a subset of these
points with no multiplicities. The projective interpretation follows
from $g(P_i,yy^{\mathsf T})=0$.

In the stated range in critical dimension, the span condition is automatic by the absolute
bound since $k<d_q$. Each point gives a possible new line, and after
adding it Theorem~\ref{thm:completion} completes the enlarged system.
Uniqueness identifies every such line with one of the $k$ lines of
the same completion. Their matrices are $g$-orthogonal and span
$\B$. At $k=0$ the intersection is empty.
\end{proof}

\section{Angle rigidity and consequences of completion}\label{sec:rigidity}
\begin{proposition}[Absolute and relative bounds]\label{prop:gerzon}
For every $d$ we have $N(d)\le \binom{d+1}{2}$. If $d\alpha^2<1$, then
\begin{equation}\label{eq:relative}
 N_\alpha(d)\le \frac{d(1-\alpha^2)}{1-d\alpha^2}.
\end{equation}
\end{proposition}
\begin{proof}
For $n$ unit representatives the rank-one projectors have Frobenius
Gram matrix $(1-\alpha^2)I+\alpha^2J\succ0$ and are independent.
For the Gram matrix $M$ of the representatives,
$n^2=(\tr M)^2\le d\tr M^2=dn(1+(n-1)\alpha^2)$.
\end{proof}

\begin{lemma}[Angle localization]\label{thm:rigidity}
If more than $\binom d2$ equiangular lines lie in $\R^d$ with
$d\ge7$, their span has dimension $d$, and their common cosine
is $1/q$ with $q$ odd and $q^2=d+2$.
\end{lemma}
\begin{proof}
Proposition~\ref{prop:gerzon} forces the span to be full. We have
$n>2d$, so the common cosine is positive. Write it as $1/q$.
By Neumann's argument \cite{LemmensSeidel1973}, the unit Gram
matrix is $I+S/q$ for an integral Seidel matrix $S$ and $-q$ has
multiplicity greater than $n/2$. It cannot have a distinct algebraic
conjugate, and is therefore a rational algebraic integer. If $q$
were even, $qI+S$ would have rank at least $n-1$ modulo two, which
is impossible. Thus $q\ge3$ is an odd integer.

Balla's theorem \cite[Theorem~1.2]{Balla2025} gives
\begin{equation}\label{eq:balla}
 N_{1/q}(d)\le\max\{D_q,2d\}.
\end{equation}
If $q^2\le d+1$, then $D_q\le\binom d2$. If $q^2\ge d+3$,
the relative bound gives $n\le d(d+2)/3\le\binom d2$.
Both contradict the size assumption.
\end{proof}

\begin{proof}[Proof of Corollary~\ref{cor:global-gap}]
Suppose $N(d)<\binom{d+1}{2}$. If $N(d)\le\binom d2$, then the conclusion
holds since $d\ge7$ and $L_q<d_q$ for all $q\ge3$. Otherwise
Lemma~\ref{thm:rigidity} forces $d=d_q$ and common cosine $1/q$. A largest system has no extension. By
Theorem~\ref{thm:completion},
\[
 N(d_q)\le D_q-L_q-1
 \le\frac{d_q^2-5}{2}-\mathbf{1}_{3\nmid q}.
\]
\end{proof}

\subsection{Two prescribed inner products}
Glazyrin and Yu \cite[Section~7, question~2]{GlazyrinYu2018}
ask whether, in exceptional dimensions $r=q^2-3$, the absence of
a tight spherical two-distance set forces the maximum down to
$r(r+1)/2$. Completion gives a partial result for the inner products
of the tight set.

\begin{corollary}\label{cor:twodist}
Let $q\ge3$ be odd, $r=q^2-3$ and $0\le k\le L_q$. A set of $r(r+3)/2-k$ unit
vectors in $\R^r$ with distinct-point inner products in
$\{1/(q+1),-1/(q-1)\}$ extends uniquely to a set of $r(r+3)/2$
unit vectors with the same permitted inner products.
\end{corollary}
\begin{proof}
Adjoin a unit vector $e$ orthogonal to $\R^r$ and replace each
point $z$ by $e/q+\sqrt{1-q^{-2}}\,z$. These points and $e$ give
$D_q-k$ lines at cosine $1/q$. Apply Theorem~\ref{thm:completion}.
Orient the added representatives to have inner product $1/q$ with
$e$ and invert the construction. These operations are inverse with
the pole $e$ fixed, so uniqueness descends as well.
\end{proof}

\section{One missing line in a larger space}\label{sec:comparison}

We first treat the case of one missing line with an explicit lower
threshold on $q$. This argument will also apply at the smaller
parameters in Table~\ref{tab:intro}.

\begin{proof}[Proof of Theorem~\ref{thm:ambient}\textup{(i)}]
Write
\[
 n=D_q-1=\frac{q^2(q^2-3)}2,\qquad
 c=\frac{q^2-1}{2},\qquad
 a=1+\frac{n-1}{q^2}=c-\frac1{q^2},\qquad L=qc.
\]
Let $G$ be the Gram matrix of representatives of squared norm $q$,
and let $M=G/q$. Then $\tr M=n$, $\tr M^2=na$. Write $\lambda$
for the largest eigenvalue of $M$. By Cauchy--Schwarz on the other
eigenvalues, padded by zeroes to a list of $R_q-1$ terms,
\begin{equation}\label{eq:hole-coarse}
 \lambda\le\frac n{R_q}+\sqrt{\frac{R_q-1}{R_q}\left(na-\frac{n^2}{R_q}\right)}
 \le\frac n{R_q}+\sqrt{n(a-n/R_q)}.
\end{equation}
For a unit $\lambda$-eigenvector $x$, Balla's projection inequality
\cite[Theorem~2.1]{Balla2025} gives
\[
 \lambda\left(\frac{\lambda^2}{a}-c\right)x_i^2\ge\lambda-c .
\]
Summing and putting $\delta=\lambda-c$ yields
\begin{equation}\label{eq:hole-proj}
 \delta\bigl(an-\lambda(\lambda+c)\bigr)\le\lambda c/q^2 .
\end{equation}

Assume first that $\delta>0$. We prove $\delta<1$ for all $q\ge5$.
For $q=5,7$ the right side of \eqref{eq:hole-coarse} is less than
$47$ and $120$, respectively. Indeed $a-n/R_q<6.1$ and $n/R_q<6$ for
$q=5$, and $a-n/R_q<9.6$ and $n/R_q<15$ for $q=7$.
Using the respective bounds for $\lambda$ in \eqref{eq:hole-proj}
gives $\delta<1$ in each case.

For $q\ge9$, $n/R_q\le a<q^2/2$ and $a-n/R_q<2q$ since
\[
 2qR_q-aR_q+n=\frac{13q^4+8q^3+3q^2+8q+2}{2q^2}>0.
\]
Hence $\lambda<7q^{5/2}/6$ and $\lambda+c<4q^{5/2}/3$.
With $a\ge0.49q^2$ and $n\ge0.48q^4$ this gives
\[
 \frac{\lambda(\lambda+c)}{an}
 <\frac{14}{9\cdot0.49\cdot0.48\,q}<\frac34 .
\]
Consequently $\delta\le4\lambda c/(q^2an)<1$. For every $q\ge5$,
substituting $\lambda<c+1$ again in \eqref{eq:hole-proj}, and using
$an-(c+1)(2c+1)=(q^2-6)(q^4-1)/4$, gives
\[
 \delta\le\frac{c(c+1)}{q^2(an-(c+1)(2c+1))}
          =\frac1{q^2(q^2-6)} .
\]

Set $B=LG-G^2=q^2M(cI-M)$. If $\delta\le0$ this matrix is positive
semidefinite. Otherwise the preceding bound and the concavity of
$q^2\mu(c-\mu)$ for $0\le\mu\le\lambda$ give
\[
 B\succeq-\frac{q^2+1}{2(q^2-6)}I\succ-I.
\]
In either case $B+I\succ0$. We have $B_{ii}=1$. As $q^2\equiv1\bmod8$,
$L$ is even and $n$ is odd. The off-diagonal entries of $B$ are
odd integers, so positivity of the principal minors of order two of
$B+I$ gives $B_{ij}=\pm1$. Each principal minor of order three is
$2+2B_{ij}B_{jl}B_{li}>0$. It follows that
$B=ee^{\mathsf T}$ for a sign vector $e$.

Since $B$ commutes with $G$, the vector $e$ is an eigenvector of
$G$ with eigenvalue $\eta$ satisfying
$\eta(L-\eta)=n=q(L-q)$. Thus $\eta=q$ or $L-q$, and the other
nonzero eigenvalues equal $L$. In the first case their multiplicity
would be $(qn-q)/L=q^2-2-4/(q^2-1)$, which is not integral.
Therefore $\eta=L-q$ and the trace gives $\rank G=q^2-2$.
The bordered Gram matrix
\[
 \begin{pmatrix}G&e\\ e^{\mathsf T}&q\end{pmatrix}
\]
has zero Schur complement on $\im G$, since
$e^{\mathsf T}G^\dagger e=n/(L-q)=q$ for the Moore--Penrose inverse
$G^\dagger$. It is positive semidefinite of the same rank. This gives
the added line in the original span, uniquely by
Lemma~\ref{lem:smallunique}.
\end{proof}

\section{Span rigidity on the critical interval}\label{sec:span}

We first locate the leading $q^2-2$ eigenvalues of the frame operator.
A fourth-moment estimate then rules out any remaining positive eigenvalue.

\begin{theorem}\label{thm:span}
There is an absolute constant $C>0$ with the following property.
For all sufficiently large odd $q$, every system of $D_q-k$ lines
with common cosine $1/q$, span dimension at most $2q^2$,
and $0\le k\le q^2-Cq$ has span dimension $d_q=q^2-2$.
\end{theorem}

In particular, this applies throughout $[d_q,R_q]$, since
$R_q=(q+2)^2-3\le2q^2$ for $q\ge5$.

\begin{proof}
Put $b=q^2-1$, $m=q^2-2$, $a=qb/2$, $n=mb/2-k$ and $B=n+b$.
If the theorem fails, we can take a sequence with $q\to\infty$,
$r=m-k$ satisfying $r/q\to\infty$, and span dimension $d\ne m$.
In fact $d>m$ by Proposition~\ref{prop:gerzon}, since $n>\binom m2$.
All implicit constants below are absolute. We use $\|\cdot\|$ for the
operator or Euclidean norm, $\|\cdot\|_{\mathrm F}$ for the Frobenius
norm and $\|\cdot\|_*$ for the sum of singular values.

\paragraph{The largest eigenvalue.}
Choose representatives $x_i$ of squared norm $q$ in their span.
Let $G$ be their Gram matrix and $F=\sum_i x_ix_i^\top$.
The Gram matrix of the $x_ix_i^\top$ is $bI+\mathbf{1}\mathbf{1}^\top$.
Its inverse is $b^{-1}(I-\mathbf{1}\mathbf{1}^\top/B)$, so for real $c_i$
and symmetric $X$ we have
\begin{equation}\label{eq:sp-bessel}
 \left\|\sum_i c_i x_ix_i^\top\right\|_{\mathrm F}^2
 =b\sum_i c_i^2+\left(\sum_i c_i\right)^2,\qquad
 \sum_i(x_i^\top Xx_i)^2
 \le b\|X\|_{\mathrm F}^2+\frac{(\tr(FX))^2}{B}.
\end{equation}
The inequality follows by orthogonal projection, as in Balla's
method~\cite{Balla2025}. Since $\tr F=nq$ and $\tr(F^2)=nB$,
the largest eigenvalue $\lambda$ is at most $\sqrt{nB}$.
Cauchy--Schwarz on the remaining $d-1$ eigenvalues gives
\[
 1-\frac{\lambda^2}{nB}
 \ge\frac{(nq-\lambda)^2}{(d-1)nB}
 \ge\frac12-o(1),
\]
since $d\le2q^2$ and $B/n=1+O(1/q^2)$. For a unit eigenvector $v$, substitute
$X=(x_i v^\top+v x_i^\top)/2$ in \eqref{eq:sp-bessel}.
The left side is $\lambda+b(x_i^\top v)^2$. Averaging over $i$ gives
\[
 f(\lambda)\le0,\qquad
 f(t)=t-a+\left(\frac b2-\frac{t^2}{B}\right)\frac tn .
\]
Thus $(1/2-o(1))\lambda\le a$, so $\lambda=O(a)$.
On $[0,\max\{a,\lambda\}]$ we now have $f'\ge1-O(1/q^2)\ge1/2$.
As $f(a)=-abk/(2nB)$, this gives
\[
 F\preceq\ell I,\qquad \ell=a+\frac{abk}{nB}=a+O(q^{-1}).
\]

\paragraph{Locating the first $m$ eigenvalues.}
Write $\lambda_1\ge\cdots\ge\lambda_d$ for the eigenvalues of $F$
and $s_j=1-\lambda_j/\ell$. The two trace identities give
\[
 \sum_j s_j(1-s_j)=\frac{n(q\ell-B)}{\ell^2}=O(1),\qquad
 \sum_j s_j^2\ge d-m,\qquad
 \sum_{j>m}(1-s_j)\le\sum_{j\le m}s_j^2.
\]
Indeed $d-2nq/\ell+nB/\ell^2$ is increasing for $\ell\ge a$
and at $a$ equals $d-m+4k/(q^2b)+4k^2/(q^2b^2)$.
The last inequality follows from $1-s_j\le1-s_j^2$.

Split $x_i=y_i\oplus u_i$ along an orthonormal eigenbasis of $F$,
initially with $y_i$ in the first $m-1$ directions. Write $F_0,F_1$
for the two frame operators, $G_0,Z$ for the Gram matrices,
$p_i=Z_{ii}$ and $C_0$ for the matrix with columns $u_i\otimes y_i$.
Thus $G_0 Z=0$. With $\circ$ denoting entrywise multiplication,
\begin{align}
 \left\|C_0 C_0^\top-F_1\otimes F_0/n\right\|_{\mathrm F}^2
 &\le b\|p\|^2,\label{eq:sp-mix}\\
 G_0^{\circ2}&=bI+\mathbf{1}\mathbf{1}^\top-2C_0^\top C_0-Z^{\circ2}.
 \label{eq:sp-sq}
\end{align}
For \eqref{eq:sp-mix}, apply \eqref{eq:sp-bessel} with
$c_i=(u_i)_h(u_i)_l-(F_1)_{hl}/n$, compress to the first block
and sum over $h,l$. Subtracting the mean decreases the sum of squares.
Equation~\eqref{eq:sp-sq} follows from $C_0^\top C_0=G_0\circ Z$.

We have $\tr Z=O(q^3)$. If $s_m\ge1/2$, use
$1-s_j\le2s_j(1-s_j)$ for $j\ge m$. Otherwise use the tail bound above
and $s_j^2\le s_j(1-s_j)$ for $j\le m$. Hence only $O(1)$ directions
in the second block have eigenvalue above $\ell/2$. Applying
\eqref{eq:sp-bessel} to their orthogonal projector bounds the sum of
fourth powers of the projected lengths by $O(q^2)$. On the other
directions the squared projected length of each $x_i$ is at most
$2(q\ell-B)/\ell=O(1/q)$, since $x_i^\top Fx_i=B$.
Thus $\|p\|^2=O(q^2)$.

The nullity of \eqref{eq:sp-sq} is at least $n-\binom m2=r$.
Since $2\ell^2/(bn)=1+O(1/q^2)$, either $s_m=O(1/q^2)$ or
$2\|F_1\otimes F_0\|/(bn)\le1-s_m/2$.
In the latter case $2C_0^\top C_0/b$ has at most $O(s_m^{-2})$
eigenvalues above $1-s_m/4$, by applying \eqref{eq:sp-mix} on the
corresponding eigenspace of $C_0 C_0^\top$.
Also $Z^{\circ2}/b$ is positive semidefinite with trace $O(1)$,
so at most $O(s_m^{-1})$ of its eigenvalues are at least $s_m/4$.
On the common orthogonal complement of the two exceptional subspaces
the right side of \eqref{eq:sp-sq} is positive definite. This proves
$s_m=O(r^{-1/2})$.

\paragraph{Compression to $m$ dimensions.}
From now on use the same notation for the split after the first $m$
directions. Put $z=\tr Z>0$ and $D=q(aI-F_0)/b$. The tail bound gives
$z/\ell\le\sum_{j\le m}s_j^2=O(r^{-1/2})$. Since $\|F_1\|\le z=o(a)$,
we have $(\ell-z)p_i\le q\ell-B$. Consequently
\begin{equation}\label{eq:sp-scale}
 \max_i p_i=O(1/q),\quad \|p\|^2=O(z/q),\quad
 \|D\|=O(q^2/\sqrt r),\quad \|D\|_{\mathrm F}^2=O(q^2+qz).
\end{equation}
The last estimate follows by expanding
$\tr((aI-F_0)^2)=bk+k^2+2az-\tr(F_1^2)$.

Write $Y_i=y_i y_i^\top$, $Yc=\sum_i c_iY_i$ and $P_y=Yp$.
In the positive definite inner product
$g(X,X')=\tr(XX')-\tr X\tr X'/q^2$ on $\Sym_m$, the $Y_i$ have Gram matrix
\[
 M=bI+L-H,\qquad
 L=\frac{\mathbf1p^\top+p\mathbf1^\top}{q},\qquad
 H=2C_0^\top C_0+Z^{\circ2}+pp^\top/q^2.
\]
Here $\|L\|\le2\sqrt n\|p\|/q=o(b)$, and \eqref{eq:sp-mix} gives
$\|H\|\le2\ell z/n+2\sqrt b\|p\|+(1+1/q^2)\|p\|^2=o(b)$.
Thus $M\succeq bI/2$. Expanding its inverse gives
\begin{equation}\label{eq:sp-inv}
 M^{-1}-b^{-1}I=-L/b^2+E,\qquad
 0\preceq E=\frac{H+(L-H)M^{-1}(L-H)}{b^2}
 \preceq\frac{2H}{b^2}+\frac{4L^2}{b^3},
\end{equation}
using $(L-H)^2\preceq2L^2+2H^2$ and $H^2\preceq bH/4$.

Choose a $g$-orthonormal basis $B_1,\ldots,B_k$ of the orthogonal
complement of the $Y_i$. Define
\[
 T(X)=X+\tfrac12(\tr X)I-b^{-1}\sum_i\tr(XY_i)Y_i,\qquad
 \mathcal L(X)=\frac{F_0XP_y+P_yXF_0}{qb^2}.
\]
We will use the positive map $\Psi$ given by
\begin{equation}\label{eq:sp-pos}
 \Psi(X)=T(X)+\mathcal L(X)
 =\sum_\nu B_\nu X B_\nu+\sum_{i,l} E_{il}Y_i X Y_l .
\end{equation}
Indeed the inverse metric operator $X\mapsto X+(\tr X)I/2$ has
fully symmetric tensor
$(\delta_{ij}\delta_{hl}+\delta_{ih}\delta_{jl}+\delta_{il}\delta_{jh})/2$.
Its expansion in the two orthogonal subspaces is
$\sum_\nu B_\nu\otimes B_\nu+\sum_{i,l}(M^{-1})_{il}Y_i\otimes Y_l$
as a tensor of pairs of indices. Subtracting
$b^{-1}\sum_iY_i\otimes Y_i$ preserves full symmetry. Exchanging the
middle indices and using \eqref{eq:sp-inv} gives \eqref{eq:sp-pos},
whose last term is positive on positive semidefinite inputs by
factorizing $E$.

We will compare the two formulas
\begin{align}
 \Psi(I)&=D+P_y/b+\mathcal L(I),\label{eq:sp-I}\\
 T(D)-(1+k/b)D
 &=\frac{qz}{2b}I+\frac q{b^2}\sum_i\bigl(ap_i-(Z^2)_{ii}\bigr)Y_i
 \succeq\frac{qz}{2b}I.\label{eq:sp-D}
\end{align}
These follow from $\tr D=(q^2k+qz)/b$,
$y_i^\top Dy_i=q(k-ap_i+(Z^2)_{ii})/b$ and $\|Z\|\le z<a$.

\paragraph{A large subspace from one representative.}
Let $W$ have columns $w_i=u_i\otimes x_i$, so $W^\top W=G\circ Z$,
and let $\Pi$ project onto $(W\mathbf1)^\perp$.
Define $S(v)e_i=Y_i v$ on the coordinate basis and
$K(v)=S(v)W^\top\Pi$. For each $j$, set $S_j=S(y_j)$ and choose
an orthogonal projector $P_j$ of rank $r-3$ whose image is orthogonal to
\[
 B_\nu y_j\quad(1\le\nu\le k),\qquad S_j\mathbf1,\qquad
 S_jp,\qquad S_jW^\top W\mathbf1 .
\]
This is possible since $m-k=r$. Write $P=P_j$ temporarily.
We have $PS_jL=0$ and $PS_jW^\top=PK(y_j)$. By \eqref{eq:sp-inv}
and $H\preceq2G\circ Z+pp^\top/q^2$,
\begin{equation}\label{eq:sp-small}
 0\preceq qPS_j E S_j^\top P
 \preceq (4q/b^2)PK(y_j)K(y_j)^\top P.
\end{equation}
Put $v_i=2G_{ji}Z_{ji}-Z_{ji}^2$. Using
$(G_0)_{ji}^2=G_{ji}^2-v_i$ in \eqref{eq:sp-pos} at $X=Y_j$ gives
\begin{equation}\label{eq:sp-local}
 PDP=P\left(qS_j E S_j^\top+\tfrac12 qp_j I-(q/b)Yv\right)P.
\end{equation}
Whenever $p_j\le4z/n$, we have
$\sum_i v_i=(Z^2)_{jj}\le zp_j$ by $GZ=Z^2$, and
$\|v\|^2=O((Z^2)_{jj}+q^2p_j^2)=O(z^2/q^4)$ by \eqref{eq:sp-scale}.
Thus \eqref{eq:sp-bessel}, compressed to the first block, gives
\[
 qp_j\sqrt m+(q/b)\|Yv\|_{\mathrm F}=O(z/q^2),
\]
where we used $z=O(q^3)$.

For $z\le q$, choose any such $j$. Put $t_i=(G_0)_{ji}$.
By \eqref{eq:sp-bessel} and $Zt=0$,
\begin{align*}
 \|K(y_j)\|_{\mathrm F}^2
 &\le\|S_jW^\top\|_{\mathrm F}^2
 =\sum_h\left\|\sum_i t_i(u_i)_h y_i x_i^\top\right\|_{\mathrm F}^2\\
 &\le b\sum_i t_i^2p_i+t^\top Zt=O(bz).
\end{align*}
Here $|t_i|\le2$ for $i\ne j$ and $|t_j|\le q$.
Equations~\eqref{eq:sp-small} and \eqref{eq:sp-local} now yield
$\|PDP\|_*=O(z/q)$, since $\|X\|_*\le\sqrt m\|X\|_{\mathrm F}$.

\paragraph{The fourth moment for $z>q$.}
For an orthonormal basis $e_h$ of the first block, put
$K_h=K(e_h)$, $U=\sum_h K_hK_h^\top$ and $V=\sum_h K_h^\top K_h$.
The preceding calculation with $t_i=y_i^\top v$ gives
$v^\top Uv=\|K(v)\|_{\mathrm F}^2\le b v^\top P_yv$.
For any $w$, the coefficients $w_i^\top\Pi w$ sum to zero, so
\[
 w^\top Vw=\left\|\sum_i(w_i^\top\Pi w)Y_i\right\|_{\mathrm F}^2
 \le b\|W^\top\Pi w\|^2 .
\]
Both $\|P_y\|_{\mathrm F}^2$ and
$\|WW^\top\|_{\mathrm F}^2=\tr(Z^2)+b\|p\|^2$ are at most
$z^2+b\|p\|^2=O(z^2)$. Hence
$\|U\|_{\mathrm F}+\|V\|_{\mathrm F}=O(bz)$.
Apply the second part of \eqref{eq:sp-bessel} to each entry of
$K(v)K(v)^\top$ as a quadratic form in $v$ on the first block.
Symmetrizing its matrix does not increase its Frobenius norm. Summing gives
\[
 \frac1n\sum_j\|K(y_j)K(y_j)^\top\|_{\mathrm F}^2
 \le\frac bn\sum_{h,l}\|K_h K_l^\top\|_{\mathrm F}^2
    +\frac{\ell^2}{nB}\|U\|_{\mathrm F}^2
 =\frac bn\|V\|_{\mathrm F}^2+\frac{\ell^2}{nB}\|U\|_{\mathrm F}^2
 =O(q^2z^2).
\]
The trace term uses
$0\preceq\sum_{h,l}(F_0)_{hl}K_h K_l^\top\preceq\ell U$.
By averaging we can choose $j$ with $p_j\le4z/n$ and
$\|K(y_j)K(y_j)^\top\|_{\mathrm F}=O(qz)$ simultaneously.
Equations~\eqref{eq:sp-small} and \eqref{eq:sp-local} now give
$\|PDP\|_{\mathrm F}=O(z/q^2)$.

\paragraph{Comparison of traces.}
For either norm $\diamond\in\{*,\mathrm F\}$,
$\|\mathcal L(X)\|_\diamond=O(\|X\|\|P_y\|_\diamond/q^2)$.
Using $\|P_y\|_*\le qz$ for $z\le q$ and $\|P_y\|_{\mathrm F}=O(z)$
for $z>q$, the preceding bounds and \eqref{eq:sp-I} give
\[
 |\tr(PD)|+\tr(P\Psi(I))+
 \frac{|\tr(P\mathcal L(D))|}{1+\|D\|}
 =
 \begin{cases}
 O(z/q),&z\le q,\\
 O(\sqrt r\,z/q^2),&z>q.
 \end{cases}
\]
On the other hand, \eqref{eq:sp-D} and
$\Psi(D)\preceq\|D\|\Psi(I)$ show that
\[
 \frac{(r-3)qz}{2b}
 \le (1+k/b)|\tr(PD)|+\|D\|\tr(P\Psi(I))
       +|\tr(P\mathcal L(D))|.
\]
If $z\le q$, then $\|D\|\le\|D\|_{\mathrm F}=O(q)$ by
\eqref{eq:sp-scale}. If $z>q$, use $\|D\|=O(q^2/\sqrt r)$ instead.
In both cases the right side is $O(z)$, contrary to $r/q\to\infty$.
\end{proof}

\subsection{From span rigidity to the unrestricted bound}
\begin{proof}[Proof of Theorem~\ref{thm:ambient}\textup{(ii)}]
For all sufficiently large $q$, $L_q\le q^2-Cq$ with $C$ as in
Theorem~\ref{thm:span}. That theorem gives the dimension of the span.
Apply Theorem~\ref{thm:completion} in this span.
\end{proof}

\begin{lemma}\label{lem:anginterval}
Let $q\ge19$ be odd. If $d_q\le d\le R_q$ and a system in $\R^d$
has $n\ge D_q-L_q$ lines, then its common cosine is $1/q$ and
$n\le D_q$. The same conclusion holds with $n\ge D_q-1$ for the
three intervals in Table~\ref{tab:intro}.
\end{lemma}
\begin{proof}
For $q\ge19$ we have $L_q<q^2$ and
\[
 D_q-q^2>\max\{2R_q,D_{q-2},R_q(R_q+2)/3\}.
\]
For the last comparison, six times the difference is
$q^4-16q^3-55q^2-32q$, positive since
$q^2-16q-55\ge2$ for $q\ge19$. The other two comparisons follow
from $R_q(R_q+2)/3>2R_q$ and
$D_q-q^2-D_{q-2}=4q^3-13q^2+10q-2>0$.
By Neumann's argument the cosine is $1/p$ for an odd $p$.
If $p<q$, \eqref{eq:balla} gives a contradiction. If $p>q$,
\eqref{eq:relative} gives
\[
 n\le\frac{d((q+2)^2-1)}{(q+2)^2-d}
 \le\frac{R_q(R_q+2)}3 ,
\]
again impossible. Finally \eqref{eq:balla} with $p=q$ gives
$n\le D_q$.

For $q=7,9,13$ put $d'=75,116,221$, respectively. In each case
$D_q-1>\max\{2d',D_{q-2}\}$. The upper bound for $p>q$ at $d'$
is respectively $1000$, $2784$ and $12376$, all strictly less
than $D_q-1$. The same argument applies.
\end{proof}
\begin{proof}[Proof of Corollary~\ref{cor:interval} and Table~\ref{tab:intro}]
If $n\ge D_q-1$, retain exactly $D_q-1$ lines. By
Lemma~\ref{lem:anginterval} their cosine is $1/q$. Theorem~\ref{thm:ambient}\textup{(i)}
now gives the excluded system in $\R^{d_q}$. The same proof for
$n\ge D_q-L_q$ uses part \textup{(ii)} for sufficiently large $q$.
For $q=7,9,13$ the endpoint exclusions are recalled in
Section~\ref{sec:applications}. At the left endpoints use
Corollary~\ref{cor:global-gap}.
\end{proof}

\section{Arithmetic applications and comparisons}\label{sec:applications}
A tight set of $D_q$ lines in $\R^{d_q}$ gives a tight spherical
$5$-design upon taking both unit vectors on each line
\cite{DGS1977}. Indeed, at $k=0$ the tensor and its contraction
in Lemma~\ref{lem:tensor} give the fourth and second moments of
the sphere, and the odd moments vanish by antipodality. Write
\[
 q=2m+1,\qquad M=m(m+1)=\frac{q^2-1}{4}.
\]
Bannai, Munemasa and Venkov \cite{BMV2005} exclude $m=3,4$.
Nebe and Venkov \cite[Theorem~4.6 and Corollary~4.7]{NebeVenkov2013}
give, in particular, the additional exclusions $m=6,10$.
For clarity we state the two further criteria that we use.

\begin{theorem}[Xu {\cite[Theorems~1.1 and~1.2]{Xu2026}}]\label{arith:xu}
Let $m$ be positive and even with $\nu_2(M)\le5$, where $\nu_p$
denotes the $p$-adic valuation. A tight spherical $5$-design in
dimension $(2m+1)^2-2$ is impossible in either of the following cases.
\begin{enumerate}[label=\textup{(\roman*)}]
\item $m\equiv1\pmod3$ and $\nu_p(M)\le1$ for all primes
$p\ge7$ with $p\equiv3\pmod4$.
\item $m\equiv0\pmod3$, $\nu_3(M)=1$, and $\nu_p(M)\le1$
for all primes $p\ge5$ with $p\not\equiv1\pmod{12}$.
\end{enumerate}
\end{theorem}

Combining these exclusions with Corollary~\ref{cor:global-gap} gives
Table~\ref{tab:numerics}. In the reference column, BMV and NV refer to
\cite{BMV2005} and \cite{NebeVenkov2013}, and X1 and X2 refer to
parts \textup{(i)} and \textup{(ii)} of Theorem~\ref{arith:xu}.
At $q=201$ the repeated prime $5$ is allowed by X1. At $q=337$
the repeated prime $13$ is allowed by X2.
\begin{table}[htbp]
\centering\small
\caption{Critical dimensions. The last column improves on the
endpoint-only bound $D_q-1$ by $L_q$ lines.}\label{tab:numerics}
\setlength{\tabcolsep}{4.8pt}
\begin{tabular}{@{}rrlcrrr@{}}
\toprule
$q$&$d_q$&$M$&Ref.&$L_q$&$D_q-1$&$D_q-L_q-1$\\
\midrule
$7$ & $47$ & $2^2\cdot3$ & BMV & $26$ & $1\,127$ & $1\,101$\\
$9$ & $79$ & $2^2\cdot5$ & BMV & $41$ & $3\,159$ & $3\,118$\\
$13$ & $167$ & $2\cdot3\cdot7$ & NV & $86$ & $14\,027$ & $13\,941$\\
$21$ & $439$ & $2\cdot5\cdot11$ & NV & $221$ & $96\,579$ & $96\,358$\\
$33$ & $1\,087$ & $2^4\cdot17$ & X1 & $545$ & $591\,327$ & $590\,782$\\
$177$ & $31\,327$ & $2^3\cdot11\cdot89$ & X1 & $15\,758$ & $490\,706\,127$ & $490\,690\,369$\\
$193$ & $37\,247$ & $2^5\cdot3\cdot97$ & X2 & $18\,736$ & $693\,688\,127$ & $693\,669\,391$\\
$201$ & $40\,399$ & $2^2\cdot5^2\cdot101$ & X1 & $20\,321$ & $816\,059\,799$ & $816\,039\,478$\\
$337$ & $113\,567$ & $2^3\cdot3\cdot7\cdot13^2$ & X2 & $57\,125$ & $6\,448\,788\,527$ & $6\,448\,731\,402$\\
\bottomrule
\end{tabular}
\end{table}

For comparison, Glazyrin and Yu \cite[Theorem~2 and Corollary~1]{GlazyrinYu2018}
give $D_q$ for $d_q\le d\le R_q$ and $q\ge19$, with $D_q-1$
when the critical endpoint is impossible. At $q=21$ our finite
interval estimate gives $96\,578$ for $439\le d\le526$, and the
critical bound is $96\,358$. At $q=33$ the corresponding values
are $591\,326$ for $1087\le d\le1222$ and $590\,782$ at $d=1087$.
The asymptotic threshold in Theorem~\ref{thm:span} is not used
for either of these finite intervals.

\begin{corollary}\label{cor:density}
There is a set of positive lower density among the odd integers
$q$ for which $N(d)\le D_q-\lfloor0.503q^2\rfloor-1$
simultaneously for all $d_q\le d\le R_q$.
\end{corollary}
\begin{proof}
Take $m=12j+10$ with $j\ge0$. If $6j+5$ and $12j+11$ are
squarefree, $M=2(6j+5)(12j+11)$ has no odd square factor,
$8\nmid m$ and $m\equiv1\bmod3$. Theorem~4.6 of
\cite{NebeVenkov2013} excludes the endpoint.
Both linear forms are prime to six. Each prime $p\ge5$ excludes
at most two classes of $j$ modulo $p^2$. For $0\le j<X$ only
$p\le\sqrt{12X+11}$ need be considered, so the number excluded is
at most
\[
 2X\sum_{l\ge5}l^{-2}+O(\sqrt X)\le X/2+O(\sqrt X).
\]
Use $q=24j+21$ and Corollary~\ref{cor:interval}, discarding finitely
many $q$. The density here refers to parameters $q$.
\end{proof}
\FloatBarrier

\section{Proportional gaps from Gram matrix congruences}\label{sec:cong}

Let $q\ge3$ be odd and put
\[
 b=q^2-1,\qquad d=d_q=q^2-2,\qquad
 D=D_q=db/2,\qquad a=qb/2.
\]
Take $n=D-k$ representatives $v_i\in\R^d$ with $v_i^{\mathsf T}v_i=q$
and $v_i^{\mathsf T}v_j=\pm1$ for $i\ne j$. Write
$X=[v_1,\ldots,v_n]$, $G=X^{\mathsf T}X$ and $F=XX^{\mathsf T}$,
so $F$ denotes the frame operator throughout this section.
All congruences are entrywise.

\begin{theorem}\label{thm:cong}
If $G^2\equiv zG\pmod m$ for integers $m\ge b/2$ and $z$, then
\[
 n=D\qquad\text{or}\qquad n\le \frac{23}{24}D.
\]
If $G^2\equiv0\pmod b$, only the second alternative is possible.
\end{theorem}

Deleting one line from a system of size $D$ gives
$G^2-aG=-ss^{\mathsf T}$ for a sign vector $s$, by block multiplication
of the original Gram matrix. The next result allows an error of this rank.

\begin{theorem}\label{thm:err}
Suppose $q\ge11$ and $m\ge b/2$ is an odd prime power coprime to $b$.
If $G^2-aG\equiv E\pmod m$ for an integral matrix $E$ of rank at most
one over $\mathbb{Q}$, then
\[
 n=D,\qquad n=D-1,\qquad\text{or}\qquad n<\frac{63}{64}D.
\]
In the middle case the system can be completed in $\R^d$.
\end{theorem}

\subsection{Two estimates for the frame}

The inner product $[B,C]=\tr(BC)-\tr(B)\tr(C)/q^2$ on real symmetric
$d\times d$ matrices is positive definite since $d<q^2$.
The matrices $P_i=v_iv_i^{\mathsf T}$ satisfy $[P_i,P_j]=b\delta_{ij}$,
so $n\le D$. Bessel's inequality applied to $B+\tfrac12\tr(B)I$ gives
\[
 \sum_i(v_i^{\mathsf T}Bv_i)^2
 \le b\tr(B^2)+\tfrac b2(\tr B)^2.
\]
For $B=(v_jw^{\mathsf T}+wv_j^{\mathsf T})/2$, cancellation of
$b(v_j^{\mathsf T}w)^2$ gives $w^{\mathsf T}Fw\le a\|w\|^2$.
With $x=k/D$ and $\mu=nq/d=(1-x)a$, the identities
$\tr F=nq$ and $\tr(F^2)=n(n+b)$ yield
\begin{equation}\label{eq:cong-frame}
 F\preceq aI,\qquad
 \|F-\mu I\|_{\mathrm F}^2=\frac{2nk}{d},\qquad
 \|X^{\mathsf T}BX\|_{\mathrm F}^2\le a^2\|B\|_{\mathrm F}^2,
\end{equation}
where the subscript denotes the Frobenius norm.
In particular $n=D$ implies $F=aI$ and $G^2=aG$.

If $s>0$ representatives lie in a subspace of dimension $d-j$, then
the trace and squared Frobenius norm of their Gram matrix give
\begin{equation}\label{eq:cong-support}
 \frac{sq^2}{s+b}\le d-j,\qquad
 s\le\frac{(d-j)b}{j+2}.
\end{equation}
Thus any hyperplane contains fewer than $2D/3$ representatives.
For $n>2D/3$, the vectors span $\R^d$ and each nonzero vector in
$\im G=\im X^{\mathsf T}$ has more than $n-2D/3$ nonzero coordinates.

\subsection{The scalar congruence}

\begin{proof}[Proof of Theorem~\ref{thm:cong}]
Suppose $0<x<1/24$. Choose $\ell\equiv z\pmod m$ closest to $\mu$ and set
\[
 T=(F-\ell I)/m,\qquad A=X^{\mathsf T}TX=(G^2-\ell G)/m.
\]
By~\eqref{eq:cong-frame}, $T\ne0$. The matrix $A$ is integral and has
$M=\#\{i:Tv_i\ne0\}$ nonzero columns since $X$ has full row rank.
Each such column belongs to $\im G$. Counting nonzero entries gives
\[
 a^2\tr(T^2)\ge\|A\|_{\mathrm F}^2>M(n-2D/3),\qquad
 \frac{\tr(T^2)}d>\frac d{q^2}\left(\frac13-x\right)\frac MD
 >\frac{2M}{9D},
\]
where $d/q^2\ge7/9$. On the other hand, orthogonality to the scalar
matrices gives
\begin{equation}\label{eq:cong-upper}
 \frac{\tr(T^2)}{d}
 =\frac{2nk}{d^2m^2}+\frac{(\mu-\ell)^2}{m^2},
 \qquad \frac{2nk}{d^2m^2}\le 2x(1-x).
\end{equation}

All diagonal entries of $A$ equal $(n+b-q\ell)/m$.
If this is nonzero, then $M=n$. Every off-diagonal entry of
$H=G^2-\mu G$ lies in $m\Z\pm(\ell-\mu)$ and hence has absolute
value at least $|\ell-\mu|$. By~\eqref{eq:cong-frame},
\[
 n(n-1)(\mu-\ell)^2\le\|H\|_{\mathrm F}^2\le a^2\,\frac{2nk}{d}.
\]
Since $q^2/d\le9/7$ and $D\ge28$,
\[
 \frac{da^2}{n(n-1)}
 =\frac{q^2/d}{(1-x)^2-(1-x)/D}<\frac32 .
\]
Thus~\eqref{eq:cong-upper} gives $\tr(T^2)/d<5x(1-x)<2n/(9D)$,
a contradiction.

If the diagonal vanishes, then $\ell=(n+b)/q$ and $\ell-\mu=bx/q$.
A symmetric matrix of rank one cannot vanish as a quadratic form
on a spanning set. Hence $\rank T\ge2$, and~\eqref{eq:cong-support}
with $j=2$ gives $n-M<D/2$. Now~\eqref{eq:cong-upper} yields
\[
 \frac{\tr(T^2)}d\le 2x(1-x)+4x^2/q^2
 \le 2x<\frac29\left(\frac12-x\right)<\frac{2M}{9D},
\]
again a contradiction. At $n=D$ we have $G^2=aG$ with
$a\equiv b/2\pmod b$, excluding the zero congruence modulo $b$.
\end{proof}

\subsection{A rank-one error}

\begin{proof}[Proof of Theorem~\ref{thm:err}]
Assume $x\le1/64$ and write $m=p^e$.
We first show that sign changes of the representatives give
\begin{equation}\label{eq:cong-sign}
 G^2-aG\equiv c_0J\pmod m
\end{equation}
for some integer $c_0$, where $J$ is the all-ones matrix.
This is immediate if $E\equiv0$. Otherwise divide $E$ by the highest
common power $p^h$ of its entries, where $h<e$. The resulting matrix
has a unit entry modulo $p^{e-h}$, is symmetric modulo this power,
and has constant diagonal modulo it. All its two-by-two minors vanish.
A unit entry therefore forces a unit diagonal entry, by the principal
minor on the same two indices. Taking that diagonal entry as pivot
expresses the matrix modulo $p^{e-h}$ as $u rr^{\mathsf T}$ with
$u$ a unit and every $r_i^2\equiv1$. As $p$ is odd, each $r_i$ is a
sign modulo $p^{e-h}$. Multiplying back by $p^h$ and switching these
signs proves~\eqref{eq:cong-sign}.

Set $H=G^2-\mu G$. By~\eqref{eq:cong-frame} and $q^2/d\le121/119$,
\[
 \frac{\|H\|_{\mathrm F}^2}{n^2m^2}
 \le\frac{2xq^2}{(1-x)d}<\frac1{30}.
\]
Each sign of $G_{ij}$ occurs at more than $2n^2/5$ ordered off-diagonal
positions. Indeed the two counts sum to $n(n-1)$ and differ by at most
$na$ since $0\le\mathbf1^{\mathsf T}G\mathbf1\le na$, while
$n>7000$ and $a/n=q/((1-x)d)<1/10$.
For each sign take a representative of least absolute value
\[
 u_\pm=c_0\pm(a-\mu)+j_\pm m,\qquad j_\pm\in\Z .
\]
Every corresponding $H_{ij}$ lies in $u_\pm+m\Z$.
The preceding estimates give $|u_\pm|<3m/10$. Define
\[
 \lambda=\mu+(u_+-u_-)/2,\qquad c=(u_++u_-)/2,\qquad
 L=G^2-\lambda G .
\]
An off-diagonal entry $L_{ij}\ne c$ requires $|H_{ij}|>7m/10$.
Even counting every diagonal entry, the fraction of entries of $L$
different from $c$ is less than
\[
 \frac{1}{30(7/10)^2}+\frac1n<\frac7{100}.
\]

We claim that $\rank L\le1$. Every nonzero vector in $\im G$ has
more than $(8/25)n$ nonzero coordinates, since
$1-2D/(3n)\ge1-128/189>8/25$.
Choose a row of $L$ with fewer than $7n/100$ entries different from $c$.
If $\rank L\ge2$, there is a nonzero vector in $\im L$ vanishing at
all indices of rows equal to this row, since the restriction to those
indices has rank at most one. Thus more than $8n/25$ rows differ from
the chosen row. Each row difference, transposed, lies in $\im G$, so
each of these rows has more than $(8/25-7/100)n=n/4$ entries different
from $c$. This contradicts the fraction just obtained.

As $G$ has rank $d>1$, $\lambda$ is a nonzero eigenvalue of $G$.
It is rational since $\lambda-a=(j_+-j_-)m/2$, hence integral.
Thus $m\mid\lambda-a$ because $m$ is odd. A symmetric matrix of rank
at most one with constant diagonal has all entries of equal absolute
value, here $|c|$ since some entry equals $c$.
By~\eqref{eq:cong-sign} all entries of $L$ are congruent modulo $m$.
Since $2|c|<m$, this proves $L=cJ$ with $c\in\Z$.

If $c=0$, then $F=\lambda I$ and~\eqref{eq:cong-frame} gives $k=0$.
Otherwise $F$ has eigenvalue $\lambda$ with multiplicity $d-1$ and
one other eigenvalue $\beta$. Write $t=a-\lambda$. Comparing diagonal
entries, traces and the unique nonzero eigenvalue of $L$ gives
\[
 c=qt-k,\qquad \beta-\lambda=qn-d\lambda=qc-2t,\qquad
 \beta(\beta-\lambda)=cn.
\]
Eliminating $\beta$ and $n$ yields
\[
 bc(c+1)-4qtc+6t^2-bqt=0.
\]
Since $m\mid t$ and $\gcd(m,b)=1$, the prime power $m$ divides
$c$ or $c+1$. Thus $c=-1$ by $0<|c|<m/2$. The equation now gives
$t=0$ or $t=q(b-4)/6$. If $t\ne0$, then
$m\le|t|\le a/64+m/2$ by $|\lambda-\mu|<3m/10$,
so $|t|\le a/32$, excluding the second root.
Hence $k=1$ and $\beta=a-q$. For a unit $\beta$-eigenvector $w$ of
$F$, put $y=\sqrt q\,w$. Then $yy^{\mathsf T}=aI-F$ and
$X^{\mathsf T}yy^{\mathsf T}X=J$, so $y$ represents the missing line.
\end{proof}

\subsection{Subsets satisfying a congruence}\label{sec:subset}
Scalar congruences also restrict proper subsystems. We retain the
critical dimension and let $q\to\infty$ through odd integers with
$k=o(q^4)$. The frame estimate \eqref{eq:cong-frame} gives
$\|F-aI\|_{\mathrm{op}}=o(a)$. In particular the representatives
span $\R^d$ and generate an integral lattice
$\Lambda=\sum_i\Z v_i$. Write $\Lambda^*$ for its dual.

\begin{lemma}\label{lem:int-rank}
If $T\ne0$ is symmetric of rank $r$ and
$v_i^{\mathsf T}Tv_j\in\Z$ for all $i,j$, then uniformly in $T$,
\[
 \frac{\tr(T^2)}{q^2}\ge
 \left(\frac13-o(1)\right)\frac{r}{r+2}.
\]
\end{lemma}
\begin{proof}
For $0\ne w\in\Lambda^*$ the fourth moment estimate preceding
\eqref{eq:cong-frame} gives
\[
 (1-o(1))a\|w\|^2
 \le\sum_i(v_i^{\mathsf T}w)^2
 \le\sum_i(v_i^{\mathsf T}w)^4
 \le\tfrac32 b\|w\|^4.
\]
Thus $\|w\|^2\ge(1/3-o(1))q$. By \eqref{eq:cong-support}
at most $(d-r)b/(r+2)$ representatives belong to $\ker T$.
All other $Tv_i$ are nonzero dual vectors, so
\[
 a\tr(T^2)\ge\sum_i\|Tv_i\|^2
 \ge(1/3-o(1))q\left(n-\frac{(d-r)b}{r+2}\right).
\]
Use $n=(1-o(1))db/2$ and $r/(r+2)\ge1/3$.
\end{proof}

\begin{theorem}\label{thm:subset}
Suppose $\varnothing\ne S\subsetneq\{1,\ldots,n\}$ and
$G\operatorname{diag}(\mathbf1_S)G\equiv zG\pmod b$ for an integer $z$.
Put $U=\sum_{i\in S}v_i v_i^{\mathsf T}$. For all sufficiently large
$q$ along the sequence there is a $w\in\Lambda^*$ with $\|w\|^2=q/3$
such that one of the following two rows holds.
\[
\begin{array}{c|c|c|c}
 |S| & U/b & z\bmod b & (w^{\mathsf T}v_i)^2\\ \hline
 q^2b/6 &(q/6)I+ww^{\mathsf T} & bq/6&(\mathbf1_S)_i\\
 (q^2-3)b/3 &(q/3)I-ww^{\mathsf T} & bq/3&1-(\mathbf1_S)_i
\end{array}
\]
\end{theorem}
\begin{proof}
Set $s=|S|$, $t=qs/d$ and $A=U-tI$. Expanding the trace gives
\[
 \tr(A^2)=s(s+b)-q^2s^2/d=bs(1-s/D)\le bD/4.
\]
This is positive since $0<s<D$. Choose $\ell\equiv z\bmod b$
nearest to $t$, and set $T=(U-\ell I)/b$. Every entry of
$X^{\mathsf T}TX$ is integral. For $i\ne j$ the distance of
$v_i^{\mathsf T}Av_j$ from zero is at least $|t-\ell|$. Therefore
\[
 n(n-1)(t-\ell)^2\le a^2\tr(A^2),\qquad
 \tr(T^2)=\frac{\tr(A^2)+d(t-\ell)^2}{b^2}
 \le(1/4+o(1))q^2 ,
\]
since $da^2/(n(n-1))\to1$. Lemma~\ref{lem:int-rank} forces
$r=\rank T$ to be bounded. Now
$d(t-\ell)^2/b^2=(\tr T)^2/d\le r\tr(T^2)/d=o(q^2)$.
Thus $\tr(T^2)\le(1/8+o(1))q^2$, and the lemma forces $r=1$.

Write $T=\epsilon ww^{\mathsf T}$ with $\epsilon=\pm1$.
The products of any two entries of $X^{\mathsf T}w$ are integers.
Dividing by a nonzero entry shows that their ratios are rational.
Consequently $X^{\mathsf T}w=\alpha u$ with $u$ a primitive integral
vector and $\alpha>0$. B\'ezout's identity gives $\alpha^2\in\Z$.
Since $w/\alpha\in\Lambda^*$, the dual minimum bound in the proof
of Lemma~\ref{lem:int-rank} rules out $\alpha^2\ge2$.
Hence $w\in\Lambda^*$.

Put $h=\ell/b$. Evaluating the identity $U/b=hI+\epsilon ww^{\mathsf T}$
at the representatives gives
\[
 \epsilon(w^{\mathsf T}v_i)^2=(\mathbf1_S)_i+s/b-qh .
\]
Both values occur, and the only two nonnegative integer squares
differing by one are zero and one. For $\epsilon=1$ we obtain
$s=bqh$ and, by taking traces, $\|w\|^2=2h$. Now
$s=w^{\mathsf T}Uw=6bh^2$, so $h=q/6$.
For $\epsilon=-1$ we have $s=b(qh-1)$ and $Uw=0$, so
$\|w\|^2=h$. The trace gives $qs=b(d-1)h$, hence $h=q/3$.
\end{proof}

At equality $n=D$ the two rows arise from any dual vector of squared
norm $q/3$. Indeed the second and fourth moments both equal $q^2b/6$
in this direction, so all pairings are $0,\pm1$. Polarization gives
\[
 \sum_i(w^{\mathsf T}v_i)^2v_iv_i^{\mathsf T}
 =bww^{\mathsf T}+(bq/6)I .
\]
Taking the support and its complement yields the two rows.
The script \path{verify_ternary.py} checks the identities on the
$28$ and $276$ lines, giving respectively $12+16$ and $100+176$.
These are direct checks at small parameters. The theorem makes no
assumption that every tight system has such a dual vector.

\subsection{A covering condition over residue rings}\label{sec:split}

We now allow arbitrary span dimension $d$.

\begin{theorem}\label{thm:split}
Let $q\ge3$ be odd. Let $v_1,\ldots,v_n$ span $\R^d$, with squared norms $q$ and
pairwise inner products $\pm1$. Put $\Lambda=\sum_i\Z v_i$ and
$b=q^2-1$. Let $p$ be a prime and $e\ge1$ an integer such that
$2e+\nu_p(2)>\nu_p(b)$. Suppose that
$\Lambda/p^e\Lambda$ is the direct sum of two free modules of ranks
$s,t$ whose union contains all but at most $u$ of the reduced vectors.
Then
\[
 \binom{d+1}{2}-n+u+1
 \ \ge\ \left\lfloor\frac{\min(s,t)^2}{9}\right\rfloor .
\]
\end{theorem}

\begin{proof}
The integral Gram matrix gives rational coordinates for every $v_i$
in any basis chosen from the vectors. Thus $\Lambda$ is an integral
lattice of rank $d$. Lift bases of the two summands to a basis of
$\Lambda\otimes\mathbb Z_p$, and write $g$ for its Gram matrix.
Put $H=g^{-1}$ and let $I$ index the covered vectors.
On symmetric matrices over $\mathbb{Q}_p$, with $A(v)=v^{\mathsf T}Av$,
consider the pairing
\[
 B(A,C)=2\operatorname{tr}(HAHC)
        -\frac{2}{b}\sum_{i\in I}A(v_i)C(v_i).
\]
For $M_i=g v_i v_i^{\mathsf T}g$ we have
$M_i(v_j)=b\delta_{ij}+1$. Hence for $i\in I$,
\[
 B(M_i,C)=-\frac{2}{b}\sum_{j\in I} C(v_j).
\]
The $M_i$ are independent since the evaluation matrix is
$bI_n+\mathbf{1}\mathbf{1}^{\mathsf T}$. Their differences for $i\in I$
lie in the radical, so $\rank B\le\binom{d+1}{2}-n+u+1$.

Write $H=\left(\begin{smallmatrix}P&R\\ R^{\mathsf T}&T\end{smallmatrix}\right)$
in the dual basis. Let $x,x'$ be integral linear forms supported on the
first block and $y,y'$ on the second. Identify $xy$ with the symmetric
matrix of their product. Since $x(v_i)y(v_i)\in
p^e\mathbb Z_p$ for $i\in I$, we obtain
\begin{equation}\label{eq:split-mixed}
 B(xy,x'y')-P(x,x')T(y,y')-R(x,y')R(x',y)\in p\mathbb Z_p .
\end{equation}
The individual blocks of $H$ may have denominators.

By integral changes of basis on the two sides, put $R$ in Smith
normal form, clearing a common denominator first and then restoring it.
Let $\ell$ count the nonzero diagonal entries of valuation at most zero,
ordered first. The last $s-\ell$ rows of $P$ have an integral right
inverse. Otherwise Smith normal form gives a primitive integral
combination of these rows lying in $p\Z_p^s$. The corresponding rows
of $R$ already lie in $p\Z_p^t$, so a primitive row $z$ would satisfy
$zH\in p\Z_p^d$. Multiplying by $g$ contradicts primitivity.
Likewise, the last $t-\ell$ rows of $T$ have an integral right inverse.
Pair the products of the selected basis elements with the products
of the columns of the two right inverses.
By \eqref{eq:split-mixed} the resulting matrix is the identity modulo
$p$, giving rank at least $(s-\ell)(t-\ell)$.

On the first $\ell$ coordinates the square block of $R$ has integral
inverse. Choose two bases $x_i,x'_j$ of the first $\ell$ coordinates
on the $P$ side so that $P(x_i,x'_j)=0$ for $i\ne j$, using independent
integral row and column operations. Choose integral forms $y_j,y'_i$
on the other side with
$R(x'_k,y_j)=\delta_{kj}$ and $R(x_k,y'_i)=\delta_{ki}$.
Pair $x_i y_j$ with $x'_j y'_i$, indexing both lists by
$j\le\lfloor\ell/2\rfloor<i\le\ell$.
The $P$ term vanishes throughout, and \eqref{eq:split-mixed} again
gives the identity modulo $p$. This gives rank at least
$\lfloor\ell^2/4\rfloor$. The first estimate suffices if
$3\ell\le 2\min(s,t)$ and the second suffices otherwise.
\end{proof}

In particular, if $s,t=d/2+o(d)$ and $u=o(d^2)$, then
$n\le (17/36+o(1))d^2$.

\section{Concluding remarks and future directions}\label{sec:further}

\subsection{The asymptotic question}
De Caen \cite{deCaen} constructed $2(d+1)^2/9$ equiangular lines
when $d=3\cdot2^{2t-1}-1$. Together with Gerzon's bound this gives
\[
 \frac29\le \limsup_{d\to\infty}\frac{N(d)}{d^2}\le\frac12.
\]
Barg and Yu \cite[(1.4)]{BargYu} record this interval, and
Glazyrin and Yu \cite[Section~7, question~4]{GlazyrinYu2018}
ask for the exact upper limit. We single out the following weaker
target.

\begin{conjecture}[Strict asymptotic gap]\label{conj:lim}
There is an absolute $\varepsilon>0$ such that
$N(d)\le(1/2-\varepsilon)d^2$ for all sufficiently large $d$.
Equivalently,
\[
 \limsup_{d\to\infty}\frac{N(d)}{d^2}<\frac12 .
\]
\end{conjecture}

The following reformulation isolates the range of possible counterexamples. Here $d$ is the actual span dimension.

\begin{proposition}\label{prop:window}
Conjecture~\ref{conj:lim} is equivalent to the existence of a fixed
$0<\eta<1$ such that, for every sufficiently large odd $q$, every
system of common cosine $1/q$ with
\[
 d_q\le d\le(1+\eta)d_q
\]
has $n\le(1-\eta)D_q$.
\end{proposition}
\begin{proof}
Assuming the conjecture, choose $\eta>0$ so small that
$(1-2\varepsilon)(1+\eta)^2<1-\eta$ and use
$D_q\ge d_q^2/2$. Conversely, if the conjecture fails, take a
sequence of systems with $d\to\infty$ and $n/d^2\to1/2$.
We may pass to the actual spans since Gerzon's bound forces their
dimensions to be asymptotic to the original ambient dimensions.
Eventually $n>2d$, so the cosine is $1/q$ with $q$ odd.
By \eqref{eq:balla}, $n\le D_q$, whence $q\to\infty$ and
$q^2\ge(1-o(1))d$. The trace inequality
$nq^2\le d(n+q^2-1)$ gives $q^2\le d(n-1)/(n-d)$.
Moreover $q^2\ge d+3$ would imply $n\le d(d+2)/3$.
Thus eventually $d\ge d_q$, $d/d_q\to1$ and $n/D_q\to1$,
contradicting the proposed bound for any fixed $\eta$.
\end{proof}

\subsection{What completion excludes}
Proposition~\ref{prop:real} reduces completion by one line to the
existence of a complex point in a projective intersection. In the
critical dimension the linear space has dimension $k-1$ for $k>0$
and the Veronese variety has dimension $d_q-1$. Their dimensions
sum to less than the ambient dimension $D_q-1$ whenever
$k<D_q-d_q+1$. Thus the projective dimension theorem alone gives
no point throughout the range $k=o(q^4)$. Flatness supplies the
additional information in our proof.

The rank obstruction \eqref{eq:integral} forces an extension at
positive deficiencies up to roughly half the critical dimension.
The sharpness example in Section~\ref{sec:flat} explains why a
better universal coefficient for flat maps alone cannot enlarge
this range. The trace comparison in Section~\ref{sec:refine}
uses the additional metric structure to pass $q^2/2$. The dimension
argument of Theorem~\ref{thm:span} addresses a different difficulty.
It proves that for $d\le2q^2$ and $k\le q^2-Cq$ the entire system
already lies in a critical-dimensional subspace.

In particular, along a putative counterexample sequence in
Proposition~\ref{prop:window}, we obtain the following implications
for each sufficiently large index.
\begin{enumerate}[label=\textup{(\roman*)}]
\item If $k\le L_q$, the system spans $d_q$ dimensions and has a
unique tight completion.
\item If $L_q<k\le q^2-Cq$, it still spans $d_q$ dimensions.
Our completion argument does not cover the whole of this range.
\item If $d>d_q$, necessarily $k>q^2-Cq$.
\end{enumerate}
Here $C$ is the absolute constant in Theorem~\ref{thm:span}.
The estimates leave open the range $q^2=o(k)$ and $k=o(q^4)$. For instance,
$k=q^3$ has the required asymptotic size and
lies beyond the completion range. Existence at these parameters
is unknown. Corollary~\ref{cor:overlap} shows how uniqueness can
persist well beyond the range in which we prove existence.
Even a gap of $0.503q^2$ changes
$n/d_q^2$ by only $O(q^{-2})$.

\subsection{Where the arithmetic argument stops}
Theorems~\ref{thm:cong} and \ref{thm:err} give gaps proportional
to $D_q$. The difficulty is to obtain suitable congruences from
near equality. To see the obstruction, delete one line from a tight
system and write its original integral Gram matrix in blocks as
\[
 \widehat G=\begin{pmatrix}G&s\\s^{\mathsf T}&q\end{pmatrix},
 \qquad \widehat G^2=a\widehat G,\qquad a=q(q^2-1)/2.
\]
Then $G^2-aG=-ss^{\mathsf T}$. In fact $G^2\equiv zG\pmod{(q^2-1)/2}$
is impossible for every $z$. After switching $s$ to the all-ones
vector, $(a-z)G_{ij}\equiv1\pmod{(q^2-1)/2}$ for all $i\ne j$ would
force all off-diagonal signs to agree since $(q^2-1)/2>2$. Such a Gram
matrix has rank at least $D_q-2>d_q$.
More generally, deletion of $h$ lines introduces a correction
$-UU^{\mathsf T}$ with $h$ columns in $U$. This motivates the
rank-one analysis in Theorem~\ref{thm:err}. Its proof uses the two
square roots of unity modulo an odd prime power and the coprimality
of that modulus with $q^2-1$. Those steps do not apply to a general
low-rank correction modulo $q^2-1$.

Theorem~\ref{thm:split} gives a second route to a proportional gap.
On a sequence with $n/d^2\to1/2$, for every admissible modulus and
any two complementary factors of ranks at least $\theta d$, at least
$(\theta^2/9-o(1))d^2$ representatives must lie outside their union.
There is no general reason for such a union to cover almost all
representatives. The lattice identities in the supplement illustrate
the same difficulty. At positive deficiency the fourth moment has
a residual term, and the integral matrix of squared representatives
is rectangular. Small real errors alone give no control of the
denominators in the moment congruences.

\subsection{Necessary conditions in finite characteristic}
The supplement gives restrictions that do survive along every
sequence in Proposition~\ref{prop:window} with $n/d^2\to1/2$.
Eventually the Gram kernel has minimum weight at least $14$ in
characteristic three and at least $16$ in every larger odd
characteristic. For each odd prime $p\parallel(q^2-1)$ the Gram
matrix has rank $d-o(d)$ modulo $p$. The span of the coordinatewise
products of its rows has a hull of dimension $n/2-o(n)$.
These estimates control small dependencies and the dimension of
a space of quadratic evaluations. They do not force the existence
of a proper subset satisfying Theorem~\ref{thm:subset}, or of a
cover as in Theorem~\ref{thm:split}. Even at equality the ternary
Hilbert function can depend on the lattice discriminant. For the
$276$ lines it is essential to distinguish all linear evaluations
from the smaller space generated by the Gram rows.

\subsection{Two remaining problems}
First, exclude tight systems for all sufficiently large odd $q$.
An infinite family would itself give the upper limit $1/2$.
Second, exclude noncompletable systems in the full window of
Proposition~\ref{prop:window}. Even if all large tight endpoints
were excluded, completability only for $k=O(q^2)$ would leave the
intermediate deficiencies above. One concrete question is whether a
congruence $G^2-zG\equiv E\bmod m$ with $m\ge (q^2-1)/2$ and an integral
representative of rank $o(q^2)$ can force completion or a proportional
gap under additional, verifiable hypotheses. Entrywise reduction to
small representatives can increase rank, and the existence of such an
error for arbitrary near-extremal systems is itself open.
In particular the coefficient $23/48$ applies in critical dimension
under the zero congruence of Theorem~\ref{thm:cong}. The strict
asymptotic gap for arbitrary real equiangular lines remains open.

\bigskip
\noindent\textbf{Supplementary material and reproducibility.}
The separate supplement gives lattice and moment identities
and the results on Gram codes and ternary evaluation. The script
\path{verify_bounds.py} checks the numerical tables and selected scalar
comparisons in the proofs by exact arithmetic. The proofs of
the completion theorems do not depend on a computer search.
The supplement and the original scripts \path{verify_bounds.py} and
\path{verify_ternary.py} are not included in this submission.

\medskip
\noindent\textbf{Lean formalization.}
The Lean 4 source, build instructions, verification logs, and independent
checks of the tables and examples are available at
\begin{center}
\url{https://github.com/Valjakas-Djaljapayan/equiangular-lines-lean}
\end{center}
The version at commit \href{https://github.com/Valjakas-Djaljapayan/equiangular-lines-lean/tree/a676ad39f7ce598974180f1d6d54d16c32cf89fd}{\texttt{a676ad3}} treats
Theorem~\ref{arith:xu} as a cited result. It verifies the equivalent
formulations of Conjecture~\ref{conj:lim} and leaves the conjecture open.

\medskip
\noindent\textbf{Declaration of generative AI use.}
The authors used ChatGPT (OpenAI) in mathematical exploration,
in developing and checking candidate proofs, in comparing
references, and in preparing the text and verification scripts.
OpenAI Codex assisted in developing and checking the Lean formalization.
The authors are responsible for the mathematical arguments,
attribution and final text.

\end{document}